\documentclass[a4paper]{amsart}
\usepackage[english]{babel}
\usepackage[utf8]{inputenc}
\usepackage[T1]{fontenc}
\usepackage{lmodern}

\usepackage[shortlabels]{enumitem}
\setlist[enumerate]{label={\arabic*.}}
\setlist[description]{font=\normalfont\itshape}

\usepackage[dvipsnames,table]{xcolor}
\usepackage[backref]{hyperref}
\hypersetup{
  colorlinks=true,
  linkcolor=Maroon,
  citecolor=OliveGreen
}

\usepackage{todonotes}

\usepackage{cleveref}
\usepackage[nopatch=footnote]{microtype}

\usepackage{setspace}
\usepackage{amsmath,amsfonts,amsthm,mathtools,amssymb}
\usepackage{mleftright}
\mleftright
\usepackage{aliascnt}
\usepackage{tikz}
\usetikzlibrary{decorations.pathreplacing,cd}

\def\Z{\mathbf{Z}}
\def\Q{\mathbf{Q}}
\def\F{\mathbf{F}}
\def\C{\mathbf{C}}

\DeclareMathOperator{\End}{End}
\DeclareMathOperator{\Hom}{Hom}
\DeclareMathOperator{\Ad}{Ad}

\DeclareMathOperator{\im}{im}
\DeclareMathOperator{\diam}{diam}
\DeclareMathOperator{\supp}{supp}
\DeclareMathOperator{\rank}{rank}
\DeclareMathOperator{\spn}{span}

\DeclareMathOperator{\adj}{adj}

\DeclareMathOperator{\Mat}{Mat}
\DeclareMathOperator{\ev}{ev}
\DeclareMathOperator{\HF}{HF}
\newcommand{\cond}[1]{\textup{(#1)}} 

\DeclareMathOperator{\tr}{tr}

\newcommand{\GL}{\mathrm{GL}}
\newcommand{\SL}{\mathrm{SL}}
\newcommand{\PSL}{\mathrm{PSL}}
\newcommand{\PGL}{\mathrm{PGL}}
\newcommand{\SU}{\mathrm{SU}}

\newcommand{\GU}{\mathrm{GU}}
\newcommand{\Fr}{\mathrm{Fr}}
\newcommand{\Alt}{\mathrm{Alt}}
\newcommand{\slie}{\mathfrak{sl}}

\newcommand{\Fb}{\overline{\F}_p}
\newcommand{\hh}{\smash[t]{\hat h}} 
\newcommand{\Hh}{\smash[t]{\hat H}} 

\newtheorem{theorem}{Theorem}[section]
\newaliascnt{lemma}{theorem}
\newtheorem{lemma}[lemma]{Lemma}
\aliascntresetthe{lemma}
\newaliascnt{proposition}{theorem}
\newtheorem{proposition}[proposition]{Proposition}
\aliascntresetthe{proposition}
\newaliascnt{conjecture}{theorem}
\newtheorem{conjecture}[conjecture]{Conjecture}
\aliascntresetthe{conjecture}
\newaliascnt{corollary}{theorem}
\newtheorem{corollary}[corollary]{Corollary}
\aliascntresetthe{corollary}

\theoremstyle{definition}
\newaliascnt{question}{theorem}

\aliascntresetthe{question}
\newaliascnt{remark}{theorem}
\newtheorem{remark}[remark]{Remark}
\aliascntresetthe{remark}
\newaliascnt{definition}{theorem}

\aliascntresetthe{definition}

\crefname{theorem}{theorem}{theorems}
\crefname{conjecture}{conjecture}{conjectures}
\Crefname{conjecture}{Conjecture}{Conjectures}
\Crefname{theorem}{Theorem}{Theorems}
\crefname{lemma}{lemma}{lemmas}
\Crefname{lemma}{Lemma}{Lemmas}
\crefname{proposition}{proposition}{propositions}
\Crefname{proposition}{Proposition}{Propositions}
\crefname{corollary}{corollary}{corollaries}
\Crefname{corollary}{Corollary}{Corollaries}
\crefname{question}{question}{questions}
\Crefname{question}{Question}{Questions}
\crefname{remark}{remark}{remarks}
\Crefname{remark}{Remark}{Remarks}
\crefname{definition}{definition}{definitions}
\Crefname{definition}{Definition}{Definitions}
\crefname{figure}{figure}{figures}
\Crefname{figure}{Figure}{Figures}
\crefname{section}{section}{sections}
\Crefname{section}{Section}{Sections}
\crefname{table}{table}{tables}
\Crefname{table}{Table}{Tables}

\title[Diameter with an element of bounded support]{Diameter of $\SL_n(\F_q)$ with generating sets containing an element of bounded support}

\author{Urban Jezernik}
\address{Urban Jezernik, Faculty of Mathematics and Physics, University of Ljubljana, Jadranska 21, 1000 Ljubljana, Slovenia; Institute of Mathematics, Physics, and Mechanics, Jadranska 19, 1000 Ljubljana, Slovenia}
\email{urban.jezernik@fmf.uni-lj.si}

\author{Matev\v{z} Mi\v{s}\v{c}i\v{c}}
\address{Matev\v{z} Mi\v{s}\v{c}i\v{c}, Faculty of Mathematics and Physics, University of Ljubljana, Jadranska 21, 1000 Ljubljana, Slovenia; Institute of Mathematics, Physics, and Mechanics, Jadranska 19, 1000 Ljubljana, Slovenia}
\email{matevz.miscic@imfm.si}
\thanks{This work has been supported by the Slovenian Research and Innovation Agency program P1-0222 and grants J1-50001, J1-70033.}

\begin{document}
\baselineskip=13pt 
\begin{abstract}
Let $A$ be a symmetric generating set of $\SL_n(\F_q)$ containing a nonidentity element whose fixed space has codimension at most $s$.
We show that every element of $\SL_n(\F_q)$ is a product of at most $(n\log q)^{C(s)}$ elements of $A$, where $C(s)=\exp(\exp(O(s^{10}\log s)))$ for $s\geq2$.
For each fixed $s$, this confirms Babai's conjecture for such generating sets.
When $s=1$ the element is a transvection, and this is a theorem of Halasi, Garonzi--Halasi--Somlai and Eberhard.
Our proof builds on this case, as we assemble a transvection from a few conjugates of the given element.
We record configurations of such conjugates in a Gram matrix whose size depends only on $s$, so that the ones we need are described by polynomials of bounded degree, and escape from subvarieties then finds them among conjugates by short words.
Over small fields, a single conjugate suffices by an adaptation of the commutator trick of Babai, Beals and Seress for permutations.
Over large fields, three conjugates in general position instead generate a classical group of degree $3s$ up to bounded index, where Babai's conjecture is known to hold.
\end{abstract}

\maketitle

\section{Introduction}\label{sec:intro}

\subsection{Diameters of finite simple groups}\label{sec:diameters}
Let $G$ be a finite group and $A$ a \emph{symmetric} generating set of $G$, that is, $1\in A$ and $A=A^{-1}$.
The \emph{diameter} of $G$ with respect to $A$, denoted $\diam(G,A)$, is the smallest $k$ such that every element of $G$ is a product of at most $k$ elements of $A$.
This quantity measures how quickly $A$ generates $G$.
A well-known conjecture of Babai predicts that for nonabelian finite simple groups the diameter is always small.

\begin{conjecture}[Babai's conjecture \cite{BabaiSeress}]\label{conj:babai}
There is an absolute constant $C$ such that every nonabelian finite simple group $G$ and every symmetric generating set $A$ of $G$ satisfy
\[
  \diam(G,A) \leq (\log|G|)^{C}.
\]
\end{conjecture}

By the classification of finite simple groups, the conjecture splits into three cases, namely groups of Lie type of bounded rank, classical groups of unbounded rank, such as $\PSL_n(\F_q)$ with $n$ tending to infinity, and alternating groups.
For groups of Lie type of bounded rank it is known to hold, by Helfgott \cite{Helfgott} for $\PSL_2(\F_p)$ and by Pyber and Szab\'o \cite{PyberSzabo} and Breuillard, Green and Tao \cite{BGT} in general.
In the other two cases it is open.

For the alternating groups $\Alt(n)$, the conjecture asks for a diameter polynomial in $n$, while the best known bound is the quasipolynomial $\exp(O((\log n)^4\log\log n))$, by Helfgott and Seress \cite{HelfgottSeress}.
For classical groups, the model case is $\PSL_n(\F_q)$, and we may work with $G=\SL_n(\F_q)$ instead.\footnote{The full preimage in $\SL_n(\F_q)$ of a generating set of $\PSL_n(\F_q)$ generates $\SL_n(\F_q)$ and has the same diameter.}
Here the conjecture asks for a diameter polynomial in $n\log q$, while the best known bounds are
\[
  q^{O(n(\log n)^2)},
  \qquad
  2^{2^{O(n^2\log n)}}(\log|G|)^{O(n^2\log n)}
  \qquad\text{and}\qquad
  (\log|G|)^{O(n^4)}\ \text{if}\ p>2n,
\]
the first by Halasi, Mar\'oti, Pyber and Qiao \cite{HMPQ} and the last two by Bajpai, Dona and Helfgott \cite{BDHdim,BDHuntwisted}.
The first comes from an argument of Biswas and Yang \cite{BiswasYang}, to which we return in \Cref{sec:loweringsl}.
None of them is polynomial in $n\log q$ when $n$ grows.

\subsection{Elements of small support}
In bounded rank, the proofs rest on a product theorem, which says that every generating set grows quickly under multiplication.
The rate of growth necessarily depends on the rank, so in unbounded rank one looks for special elements to start from.
The alternating groups suggest one, namely a generator that moves few points.
The \emph{support} of a permutation is the number of points it moves, and a single generator of smallish support already forces polynomial diameter.
Indeed, Babai, Beals and Seress \cite[Thm.~1.1]{BBS} show that Babai's conjecture holds for generating sets of $\Alt(n)$ containing an element of support at most $n/(3+\epsilon)$, for any $\epsilon>0$.

Pyber suggested an analogous approach to $\SL_n(\F_q)$, as recorded by Halasi \cite[\S1]{Halasi}.
For $h\in\GL_n(\F_q)$ let the \emph{support} of $h$ be $\supp(h)=\rank(h-1)$, the codimension of its fixed space, which is the linear analogue of the support of a permutation.\footnote{Part of the literature calls this the degree of $h$ and uses support for the smallest codimension of an eigenspace \cite{LarsenShalevTiep,EberhardJezernik}. This makes no essential difference, as our main theorem also holds for that notion with the bound on the support doubled (see \Cref{rem:eigenspace}).}
Pyber's programme for a generating set of $\SL_n(\F_q)$ has three steps.
\begin{enumerate}
  \item Find a nonidentity element of support at most $cn$, for some $c<1$, as a word in the generators of length polynomial in $n\log q$.
  \item Push the support of such an element down to its minimum, again by words of polynomial length.
  \item Bound the diameter for generating sets containing an element of minimal support.
\end{enumerate}
Of the three steps, only the third has been carried out in general.
In $\SL_n(\F_q)$ the elements of support $1$ are the transvections,\footnote{If $h\in\SL_n(\F_q)$ has support $1$, then $h-1=d\otimes\varphi$ is the map $v\mapsto\varphi(v)d$ for some $d\neq0$ and $\varphi\neq0$, and $1=\det h=1+\varphi(d)$ forces $\varphi(d)=0$, so $h$ is a transvection in the classical sense.} and the following theorem settles the third step.

\begin{theorem}[Halasi \cite{Halasi}, Garonzi--Halasi--Somlai \cite{GHS}, Eberhard \cite{Eberhard}]\label{thm:halasi}
Let $n\geq2$ and let $A$ be a symmetric generating set of $\SL_n(\F_q)$ containing a transvection.
Then $\diam(\SL_n(\F_q),A)\leq(n\log q)^{C}$ for an absolute constant $C$.
\end{theorem}

Halasi proved this for prime fields, and the extension to all finite fields and to the other classical groups generated by transvections is due to Garonzi, Halasi and Somlai, and to Eberhard.
The first two steps remain open, and have so far only been handled for random generators over fields of bounded size \cite{EberhardJezernik}.

\subsection{Babai's conjecture for bounded support}\label{sec:contributions}
In this paper we complete the second step of Pyber's programme for elements of bounded support, and push their support all the way down to one.
Together with \Cref{thm:halasi}, this proves Babai's conjecture for generating sets of $\SL_n(\F_q)$ containing such an element.
The following is our main result.

\begin{theorem}\label{thm:main}
Let $s\geq2$, and let $A$ be a symmetric generating set of $G=\SL_n(\F_q)$ containing a nonidentity element of support at most $s$.
Then
\[
  \diam(G,A) \leq (n \log q)^{C(s)},
  \qquad
  C(s)=\exp(\exp(O(s^{10}\log s))).
\]
If $q$ is prime, the same holds with $C(s)=\exp(O(s\log s))$.
\end{theorem}

When $s=1$, the element is a transvection, and this case is \Cref{thm:halasi}, which we do not reprove but build on.
Our theorem is a counterpart of the theorem of Babai, Beals and Seress, although only for bounded support.
It holds for every $s\geq2$, as the implied constants are absolute, but $C(s)$ grows with $s$, so the bound is polynomial in $n\log q$ only for bounded $s$.

\subsection{Outline of the proof}\label{sec:methods}
Throughout, $q=p^e$ is a power of a prime $p$, $V=\F_q^n$, $G=\SL(V)=\SL_n(\F_q)$, and $\log$ is the base-$2$ logarithm, so that $\log q\geq1$.
Let $A$ be a symmetric generating set of $G$, and write $A^m$ for the set of products of $m$ elements of $A$.
If some $A^{m}$ contains a transvection, then \Cref{thm:halasi} applies to the generating set $A^{m}$ and hence
\begin{equation}\label{eq:reduction}
  \diam(G,A)\leq m\cdot\diam(G,A^{m})\leq m (n\log q)^{O(1)}.
\end{equation}
So it suffices to find a transvection in $A^{m}$ for some $m$ polynomial in $n\log q$.
To see what this involves, we first recall how supports are lowered for permutations and in previous work on $\SL_n(\F_q)$, and then explain how we proceed.

\subsubsection{Lowering the support in alternating groups}\label{sec:loweringalt}
Babai, Beals and Seress prove their theorem by lowering the support with a \emph{commutator trick}.
Let $\tau\in\Alt(n)$ move a set $S$ of $s$ points, and let $\sigma\in\Alt(n)$.
The commutator $[\tau, \sigma\tau\sigma^{-1}]$ moves at most $3|S\cap\sigma(S)|$ points.\footnote{We use the convention $[x,y]=xyx^{-1}y^{-1}$.}
For a random permutation $\sigma$ the overlap $S\cap\sigma(S)$ has $s^2/n$ points on average.
A random word of length polynomial in $n$ does almost as well (see the proof of \cite[Prop.~6.3]{HelfgottSurvey}).
So a single commutator takes the support from $s$ to about $3s^2/n$, which is smaller as soon as $s<n/3$, and after $O(\log\log n)$ rounds we end with a $3$-cycle.
The trick works because genericity is on our side, as a conjugate in general position overlaps $\tau$ in few points.

If $s$ is bounded, we can do better, since even a single commutator suffices.
Indeed, $[\tau,\sigma\tau\sigma^{-1}]$ is a $3$-cycle once $S$ and $\sigma(S)$ share exactly one point (see \cite[\S3]{BabaiSeressSym}).
This depends only on where $\sigma$ sends the $s$ points of $S$, so a suitable $\sigma$ is reached by a word of length less than $n^s$.

\subsubsection{Lowering the support in \texorpdfstring{$\SL_n(\F_q)$}{SL\_n(F\_q)}}\label{sec:loweringsl}
Here, supports have so far been lowered by a linear version, due to Biswas and Yang \cite{BiswasYang}, of an earlier argument of Babai and Seress for permutations \cite{BabaiSeressSym}, which predates the commutator trick and combines commutators with powers.
In each round, the element is commuted with an element prescribed on a small subspace, so as to plant irreducible factors of distinct prime degrees in the characteristic polynomial of the commutator.
A suitable power of the commutator then kills most of its characteristic polynomial, and this lowers the support.
Halasi, Mar\'oti, Pyber and Qiao improved the powering step \cite[Lem.~2.1]{HMPQ}, which gives the first bound in \Cref{sec:diameters}.
Both the element with a prescribed action and the power are, however, words of length exponential in $n$.

Why not use commutators alone instead, as Babai, Beals and Seress do?
Let $h=1+\theta\in\SL_n(\F_q)$ have support $s$, and let $h'=1+\theta'$ be a conjugate of $h$.
By a short computation,
\begin{equation}\label{eq:commsupport}
  \supp[h,h']=\rank(\theta\theta'-\theta'\theta).
\end{equation}
The overlap $S\cap\sigma(S)$ from permutations thus gets replaced by the products $\theta\theta'$ and $\theta'\theta$, which record how the image of each of $\theta$ and $\theta'$ sits relative to the kernel of the other.
For a conjugate $h'$ in general position, both products have rank $s$ and their images meet trivially, so the commutator has support $2s$.
Genericity is now against us.
The support drops only on a proper closed subset of the conjugates, and short random words tend to avoid such sets.

Counting as in permutations does not help either, even for bounded support.
The conjugates $h'$ for which $[h,h']$ is a transvection are cut out by polynomial conditions of low degree on $\theta'$, but there are about $q^{2s(n-s)}$ possibilities for $\theta'$, so counting only gives words of length exponential in $n$.

\subsubsection{Configurations of conjugates}\label{sec:introescape}
We get around both obstacles by describing good configurations of conjugates through polynomials of low degree, and reaching them by short words through this description rather than by random words or by counting.
As in the commutator trick, we assemble the transvection from a few conjugates of $h$.
Over small fields it is a single commutator $[h,h']$, and over large fields a word in three conjugates in general position.
In both cases what matters is how the images and kernels of the conjugates sit relative to each other, as in \eqref{eq:commsupport}.
As $h-1$ has rank $s$, this information for $k$ conjugates fits into a single $ks\times ks$ matrix, which we call their \emph{Gram matrix}.
Its size does not depend on $n$, and yet its blocks record how the image of each conjugate meets the kernel of each other one, and when it is invertible, it also records the span of the images and the group the conjugates generate on it.
So all the conditions on conjugates that we need are polynomial conditions on the Gram matrix, of degree independent of $n$.

We then choose a \emph{target}, a configuration of conjugates of $h$ from which a transvection can be read off.
A \emph{witness} is a configuration of conjugates of $h$ by arbitrary elements of $G$ meeting the target, and a \emph{certificate} at it is a polynomial in the Gram matrix that does not vanish there and whose nonvanishing forces the target.
Passing from a witness to conjugates by short words is then a standard step, called \emph{escape from subvarieties},\footnote{Versions of this appear in the work of Eskin, Mozes and Oh \cite[Prop.~3.2]{EMO}, and in the context of diameter bounds in the work of Helfgott \cite[Prop.~4.1]{HelfgottSL3}, Breuillard, Green and Tao \cite[Lem.~3.11]{BGT}, and Pyber and Szab\'o \cite[Escape Lemma]{PyberSzabo} (see also \cite[\S5.1]{HelfgottSurvey}).} which moves a point out of a proper subvariety by a short word as soon as some translate of the point lies outside it.
As the Gram matrix has bounded size, escape gives such conjugates by words of length polynomial in $n$, as long as the certificate has bounded degree (following Bajpai, Dona and Helfgott \cite{BDHuntwisted}).
The work therefore lies in the configurations, namely in finding a target whose certificate has degree bounded independently of $n$, and, for large fields, independently of $q$ as well.
As escape only leaves subvarieties, the target has to be an open condition, and how we arrange this depends on the size of the field.

\subsubsection{Small fields}\label{sec:introsmall}
Over small fields the situation is simplest, as closed conditions are open there, since an element $t\in\F_q$ vanishes if and only if $1-t^{q-1}\neq0$.
We can therefore aim straight at the target suggested by \Cref{sec:loweringalt}, a conjugate $h'$ for which the commutator $[h,h']$ is a transvection.
This is the commutator trick, asked to lower the support all the way to one in a single step.
By \eqref{eq:commsupport} it suffices that $\theta\theta'=0$ and that $\theta'\theta$ has rank one.
In the Gram matrix of the pair $(h,h')$, this says that one off-diagonal block vanishes and the other has rank one.
We certify this in degree $2qs^2$, by asking that the first block vanishes and the second equals its value at a witness.
A witness can be written down by hand, so escape gives the following.

\begin{theorem}[small fields]\label{thm:fixedp}
Let $s\geq1$, and let $A$ be a symmetric generating set of $G=\SL_n(\F_q)$ containing a nonidentity element of support at most $s$.
Then
\[
  \diam(G,A)\leq n^{O(qs^2)}.
\]
\end{theorem}

The exponent here grows with $q$.
So does the degree of any certificate for this target, because the conjugates $h'$ for which $[h,h']$ is a transvection lie in a proper closed subset.
For large fields, we instead need a target from which a transvection can be extracted with a certificate of degree independent of $q$.

\subsubsection{Large fields}\label{sec:introlarge}
The structural fact which makes bounded support tractable is that conjugates of $h$ in general position generate a group of bounded rank, which brings us back to the setting where Babai's conjecture is known.
Let $h_i=1+\theta_i$ be $k$ conjugates of $h$, and suppose that their images span a subspace $U$ complementary to the intersection $W$ of their kernels.
Then the group they generate, which we call the \emph{block group}, acts on the block $U$, of dimension at most $ks$, and trivially on $W$.
It sits inside a copy of $\SL(U)$ embedded blockwise in $G$, and transvections of $U$ are transvections of $V$.\footnote{For $s=1$ this is how Halasi reduces his theorem to rank one \cite[Thm.~3.2]{Halasi}, and our argument recovers this reduction (see \Cref{rem:halasi}).}

Concretely, we take three conjugates of $h$.
Our target asks that their Gram matrix is invertible, so that the block has dimension exactly $3s$, that the block group acts absolutely irreducibly on the Lie algebra $\slie(U)$, and that it is larger than Jordan's theorem allows for groups of order prime to $p$.
These are open conditions, certified in degree bounded in terms of $s$.
\emph{Over prime fields} they force the block group to be all of $\SL(U)\cong\SL_{3s}(\F_p)$, by theorems of Nori \cite{Nori} and Guralnick \cite{Guralnick}.
After this, the bounded-rank case of Babai's conjecture, in the explicit form of Bajpai, Dona and Helfgott \cite{BDHuntwisted}, gives a transvection of the block as a short word in the triple.
\emph{Over non-prime fields} the triple may instead generate a special linear or special unitary group over a subfield, and no certificate of bounded degree can rule this out.
We handle these cases with the help of an explicit version of a theorem of Larsen and Pink \cite{LarsenPink} due to Bajpai and Dona \cite{BajpaiDona}, and a more recent bounded-rank theorem of Bajpai, Dona and Helfgott \cite{BDHdim} produces a transvection in them.

The witness comes from a theorem of Gerhardt \cite{Gerhardt}.
It shows that over an uncountable algebraically closed field, some three conjugates of an element of support $s$ in $\SL_{3s}$ generate a Zariski dense subgroup.\footnote{The same does not hold in general for two conjugates in $\SL_{2s}$. For instance, two conjugates of an involution generate a dihedral group (see also \Cref{rem:twoconj}). This is why we work with three conjugates.}
A Schwartz--Zippel count then brings the witness down to $\F_q$ for $q$ large in terms of $s$.

\begin{theorem}[large fields]\label{thm:largep}
Let $s\geq2$, and let $A$ be a symmetric generating set of $G=\SL_n(\F_q)$ containing a nonidentity element of support at most $s$.
Then
\[
  \diam(G,A)\leq(n\log q)^{C(s)},
  \qquad
  C(s)=\exp(\exp(O(s^{10}\log s))),
\]
provided that $q > C(s)$.
If $q$ is prime, the same holds with $C(s)=\exp(O(s\log s))$.
\end{theorem}

Together with \Cref{thm:fixedp} for $q\leq C(s)$, this proves \Cref{thm:main}.

\subsection{Explicit constants and sharper bounds}\label{sec:introbounds}
We now explain where the constants in our theorems come from, and show that in many cases they can be made much smaller.

\subsubsection{Where the constants come from}\label{sec:introconstants}
The constant $C(s)$ in our main theorem is governed by the degree $D$ of the certificate over large fields.
Escape turns this certificate into words of length $n^{O(D)}$, so the exponent in \Cref{thm:largep} is of order $D$.
The large-field argument applies once $q$ is larger than about $9sD$, so for smaller $q$ the exponent $O(qs^2)$ of \Cref{thm:fixedp} is of order $D$ as well, up to a polynomial factor in $s$.
It remains to see how large $D$ is.

Over prime fields, our target consists of three conditions, namely \emph{invertibility} of the Gram matrix, absolute \emph{irreducibility} of the action of the block group on $\slie(U)$, and \emph{largeness} of the block group, meaning that it is larger than Jordan's theorem allows for groups of order prime to $p$.
Invertibility and irreducibility are certified in degree polynomial in $s$, so $D$ is dominated by largeness.
Jordan's theorem says that every finite subgroup of $\GL_N(\C)$ has an abelian normal subgroup of index bounded in terms of $N$ only.
Let $J(N)$ be the smallest such bound.
Collins showed that $J(N)=(N+1)!$ for $N\geq71$ \cite{Collins}.
By a version of this theorem over $\F_p$ due to Nori \cite{Nori}, a block group of order prime to $p$ satisfying irreducibility has at most $3s\cdot J(3s)$ elements.
We therefore certify largeness by asking that short words in the three conjugates take more than $3s\cdot J(3s)$ distinct values, which costs degree about $27s^3J(3s)^3=2^{(9+o(1))s\log s}$.
This gives the constant of \Cref{thm:main} for prime fields.

Over general fields, irreducibility and largeness are replaced by conditions which give the hypotheses of the theorem of Larsen and Pink, whose constants were made explicit by Bajpai and Dona \cite{BajpaiDona}.
Their largeness threshold is doubly exponential in $s$, and this is where the double exponential in \Cref{thm:main} comes from.

\subsubsection{Sharper bounds}\label{sec:introunipotent}
Over prime fields, largeness can often be dropped, and with it the dominant part of the degree.
Indeed, the block group contains the restrictions of the three conjugates to the block, and these have the same order as $h$.
This order can rule out small block groups of order prime to $p$ in two ways.

The first is when $p$ divides the order of $h$.
Equivalently, $h$ is not semisimple, and this includes every nonidentity unipotent element.
The block group then has an element of order $p$, and the theorems of Nori and Guralnick identify it without largeness.
The degree of the certificate drops to $O(s^8)$, and the threshold and the exponent become polynomial in $s$.
This gives the following.

\begin{theorem}[elements of order divisible by $p$]\label{thm:unipotent}
Let $p$ be a prime, let $s\geq1$, and let $A$ be a symmetric generating set of $G=\SL_n(\F_p)$ containing an element of support at most $s$ whose order is divisible by $p$.
Then
\[
  \diam(G,A)\leq n^{O(s^{11})}(\log p)^{O(s^2)}.
\]
\end{theorem}

The second is when the order of $h$ is larger than $3s\cdot J(3s)$, as largeness then holds automatically, and the degree again drops to $O(s^8)$.
This case contains many semisimple elements.
For instance, the diagonal element with eigenvalues $\lambda$ and $\lambda^{-1}$ once each and $1$ otherwise has support $2$, and its order exceeds $6\cdot J(6)$ for most $\lambda\in\F_p^\times$ once $p$ is large.
So our argument needs the full exponent of \Cref{thm:main} only for semisimple elements of small order, such as the element acting as $-1$ on a plane and trivially on a complement.
For them, the order of $h$ alone does not exclude that the three conjugates generate a small block group of order prime to $p$, and for the element just mentioned this really happens (see \Cref{rem:F3needed}).

\subsection{Reader's guide}\label{sec:guide}
\Cref{sec:escape} proves the escape lemmas, which turn a witness and a certificate of degree $D$ into conjugates by words of length $n^{O(D)}$.
\Cref{sec:conjugates} introduces the Gram matrix of a tuple of conjugates, and shows how it records their products, the span of their images and the group they generate.
\Cref{sec:bounded} treats small fields by the commutator trick and proves \Cref{thm:fixedp}.
It comes first, as it shows the common pattern of target, certificate and witness in its simplest form.

The large fields take the remaining two sections, and we treat prime fields separately, as their argument is simpler and their constants are single rather than double exponential in $s$.
\Cref{sec:large} introduces the three conditions on triples of conjugates, shows that they force the block group to be $\SL_{3s}(\F_p)$, certifies them, and finds a witness through Gerhardt's theorem and a counting argument.
It then proves \Cref{thm:largep} for prime fields, and \Cref{thm:unipotent}.
\Cref{sec:fq} extends this to all finite fields, where the block group may be a special linear or special unitary group over a subfield.
It identifies the block group through the theorem of Larsen and Pink, which requires a condition on polynomial equations of higher degree in place of irreducibility, and proves \Cref{thm:largep} in general, thereby completing the proof of \Cref{thm:main}.

One reduction is common to the proofs of \Cref{thm:fixedp,thm:largep,thm:unipotent}.
Their bounds increase with $s$, where in \Cref{thm:largep} we choose $C(s)$ increasing, so we may assume that the given element of $A$ has support exactly $s$.
For \Cref{thm:largep,thm:unipotent} we may also assume that $s\geq2$, as otherwise the element is a transvection and \Cref{thm:halasi} applies.

\subsection*{AI disclosure}

After we posed the problem of carrying out the second step of Pyber's programme for elements of bounded support, essentially all of the mathematical arguments in this paper were found by Anthropic's Claude Opus 5.5 in response to our prompts.
The model first found the argument for unipotent elements of support $2$ over large prime fields, including the notion of the block group and the use of Nori's theorem.
On further prompting, it extended the argument to all elements of bounded support over large prime fields, using Gerhardt's theorem, and then treated small prime fields.
We verified all proofs, filled in details, simplified the arguments and decided how to present the results.
The model then wrote a first draft, which we edited and restructured, abstracting repeated parts such as the escape lemmas and the Gram matrix.
Finally, the model extended the argument to all finite fields using the theorem of Larsen and Pink.
Its version was considerably more complicated than necessary, for instance in the conditions on the Gram matrix, and we simplified and revised it.
The model found the theorems of Gerhardt and Nori in the literature by itself, and we checked all references ourselves.
We take full responsibility for the content of the paper.

\subsection*{Formalisation}

Claude has formalised \Cref{thm:main,thm:fixedp,thm:largep,thm:unipotent} and \Cref{rem:eigenspace} in Lean~4, see \cite{Lean}.
It has also formalised, in the form we need, the main external results from the literature that we use, namely the case of transvections (\Cref{thm:halasi}), the bounded rank theorems of Bajpai--Dona--Helfgott (\Cref{thm:boundedrank,thm:boundedrankq}), the theorem of Nori (\Cref{thm:noriC}), the theorem of Larsen and Pink as made explicit by Bajpai and Dona (\Cref{thm:bajpaidona}), and results of Gerhardt (\Cref{thm:gerhardt}),  Heintz \cite{Heintz} and Steinberg \cite{MalleTesterman}.
The proofs in this formalisation sometimes deviate from the proofs in the literature.
The formalisation uses two results as hypotheses, namely the results of Guralnick (\Cref{thm:guralnick}) and Collins \cite{Collins}.
They were not formalised due to their complexity.
Both are needed only for the sharper bounds over prime fields in \Cref{thm:main,thm:largep} and \Cref{rem:eigenspace}, and the former also for \Cref{thm:unipotent}.
In particular, \Cref{thm:main} with $C(s)=\exp(\exp(O(s^{10}\log s)))$ is formalised for all finite fields without any hypotheses.

\section{Escaping into general position}\label{sec:escape}

In every regime of the proof, we first find a configuration of conjugates of $h$ by arbitrary elements of $G$ at which a certificate does not vanish, and then move it to conjugates by \emph{short} words.
This step is the same in all regimes, and we treat it in this section.

The argument is a form of escape from subvarieties, as described in \Cref{sec:introescape}, which moves a point out of a proper subvariety $Z$ by a short word, provided that some translate of the point lies outside $Z$.
The escape lemmas below hold for an arbitrary group and an arbitrary field, so in this section $G$ denotes any group, not necessarily $\SL_n(\F_q)$, and $\F$ any field.

\subsection{The spanning lemma}
Escaping is based on the elementary observation that an increasing chain of subspaces must stop, and when it stops it is invariant.
We state it here for an arbitrary set $\Sigma$ of linear maps, which is the generality we need later.
We write $\Sigma^k$ for the set of products of $k$ elements of $\Sigma$.

\begin{lemma}\label{lem:spanning}
Let $M$ be a finite-dimensional vector space.
Let $\Sigma$ be a set of linear endomorphisms of $M$ containing $1$, let $0\neq v\in M$, and let $M_v$ be the smallest $\Sigma$-invariant subspace containing $v$.
Then the vectors $gv$ with $g\in\Sigma^{d-1}$ span $M_v$, where $d=\dim M_v$.
\end{lemma}

\begin{proof}
Put $\mathcal{S}_k=\spn\{gv\mid g\in\Sigma^{k}\}$, so that $\mathcal{S}_0\leq\mathcal{S}_1\leq\cdots\leq M_v$ since $1\in\Sigma$.
If $\mathcal{S}_{k+1}=\mathcal{S}_k$, then $\sigma\mathcal{S}_k\leq\mathcal{S}_{k+1}=\mathcal{S}_k$ for every $\sigma\in\Sigma$, so $\mathcal{S}_k$ is $\Sigma$-invariant, and as it contains $v$ it equals $M_v$.
The dimensions increase strictly from $\dim\mathcal{S}_0=1$ until the chain stops growing, and they are at most $d$, so $\mathcal{S}_{d-1}=M_v$.
\end{proof}

Note that if the elements of $\Sigma$ are invertible, we may view $M$ as a module for the group $\langle\Sigma\rangle$ they generate, and then $M_v$ is the submodule generated by $v$.

\subsection{Escaping from linear conditions}
The simplest case of escape is when the subvariety $Z$ is a hyperplane, that is, when the condition is the nonvanishing of a linear functional $F$, and then the spanning lemma does the job.

\begin{lemma}\label{lem:escape}
Let $M$ be a finite-dimensional $\F[G]$-module, let $v\in M$, and let $F\in M^*$ be a linear functional with $F(yv)\neq0$ for some $y\in G$.
If a symmetric set $A$ generates $G$, then there is $x\in A^{m}$ with $F(xv)\neq0$, where $m<\dim\langle Gv\rangle\leq\dim M$.
\end{lemma}

\begin{proof}
By \Cref{lem:spanning}, applied to the image of $A$ in $\End(M)$, the vectors $xv$ with $x\in A^{m}$ and $m=\dim\langle Gv\rangle-1$ span $\langle Gv\rangle$.
The functional $F$ does not vanish at $yv\in\langle Gv\rangle$, so it does not vanish at all of these spanning vectors.
\end{proof}

So if some translate of $v$ avoids the hyperplane $\ker F$, then already a translate by a word of length less than $\dim M$ does.

\subsection{Escaping from polynomial conditions}\label{sec:escapepoly}
The conditions we actually have to meet in this paper are not linear.
Instead, they are the nonvanishing of polynomials of bounded degree.
So we want to allow the linear functional $F$ of \Cref{lem:escape} to be a polynomial of higher degree in the coordinates of the module.
For a general subvariety $Z$ this is the escape of Bajpai, Dona and Helfgott, which moves a point out of $Z$ by a word of length about $(d+1)D^{d+1}$, where $d=\dim Z$ and $D=\deg Z$ \cite[Cor.~3.3]{BDHuntwisted}.
This is exponential in $d$, and in our applications $d$ is of order $ns$, while we will need words of length polynomial in $n$.

The way around this is to linearize.
On the space of polynomials of degree at most $D$, evaluation at a point is a linear functional, and the group acts by substitution.
The hypersurface $F=0$ thus becomes a hyperplane, where \Cref{lem:escape} applies.\footnote{Bajpai, Dona and Helfgott linearize in this way in the case of $A\subseteq\GL_N$ acting on $\Mat_N$ by left multiplication, moving the identity \cite[Prop.~3.6]{BDHuntwisted}.}
The price is that the dimension grows from $\dim M$ to roughly $(\dim M)^D$, which is still polynomial for fixed $D$.

We will need the linearization for an arbitrary finite-dimensional $\F[G]$-module $M$.
For $D\geq0$ let $\mathcal{P}_D(M)$ be the space of polynomials of degree at most $D$ with coefficients in $\F$, in the coordinates of $M$ with respect to some basis.
We regard its elements as formal polynomials, not as functions on $M$, and $G$ acts on it by linear substitution, $(x\cdot f)(Y)=f(x^{-1}Y)$, which preserves the degree.

\begin{lemma}\label{lem:escapepoly}
Let $M$ be a finite-dimensional $\F[G]$-module, let $v\in M$, and let $F\in\mathcal{P}_D(M)$ satisfy $F(yv)\neq0$ for some $y\in G$.
If a symmetric set $A$ generates $G$, then there is $x\in A^{m}$ with
\[
  F(xv)\neq0
  \quad\text{and}\quad
  m<(\dim M+1)^{D}.
\]
\end{lemma}

\begin{proof}
Consider the module $\mathcal{P}_D(M)$ with the action above, and the evaluation functional $\ev_v\colon\mathcal{P}_D(M)\to\F$, $\ev_v(f)=f(v)$.
Then $\ev_v(x\cdot F)=F(x^{-1}v)$ for every $x\in G$, so the hypothesis says that $\ev_v(y^{-1}\cdot F)\neq0$.
\Cref{lem:escape}, applied to the module $\mathcal{P}_D(M)$, the vector $F$ and the functional $\ev_v$, gives $z\in A^{m}$ with $\ev_v(z\cdot F)\neq0$ and $m<\dim\mathcal{P}_D(M)$.
Here $\dim\mathcal{P}_D(M)\leq(\dim M+1)^{D}$, since a monomial of degree at most $D$ is determined by a sequence of $D$ choices among the coordinates and the constant $1$.
Since $A$ is symmetric, $x=z^{-1}$ lies in $A^{m}$, and $F(xv)=\ev_v(z\cdot F)\neq0$.
\end{proof}

\subsection{Escaping from conditions on tuples}
We will also meet the situation where several points of a module $M$ have to escape at once, each by its own short word, from a condition on $M^k$.
We move them one copy of $M$ at a time, freezing the others.\footnote{This is the same as in \cite[Cor.~3.5]{BDHuntwisted} for tuples of matrices.}

\begin{lemma}\label{lem:escapeslots}
Let $M$ be a finite-dimensional $\F[G]$-module, let $v_1,\dots,v_k\in M$, and let $F(Y_1,\dots,Y_k)$ be a polynomial with coefficients in $\F$ in the coordinates of $Y_1,\dots,Y_k\in M$, of degree at most $D$ in the coordinates of each $Y_i$ separately.
Suppose that $F(y_1v_1,\dots,y_kv_k)\neq0$ for some $y_1,\dots,y_k\in G$.
If a symmetric set $A$ generates $G$, then there are $x_1,\dots,x_k\in A^{m}$ with
\[
  F(x_1v_1,\dots,x_kv_k)\neq0
  \quad\text{and}\quad
  m<(\dim M+1)^{D}.
\]
\end{lemma}

\begin{proof}
Suppose that for some $j\leq k$ we have found $x_1,\dots,x_{j-1}\in A^{m}$ with $F(x_1v_1,\dots,x_{j-1}v_{j-1},y_jv_j,\dots,y_kv_k)\neq0$, which for $j=1$ is the hypothesis.
Freezing every $Y_i$ with $i\neq j$ leaves the polynomial
\[
  F_j(Y)=F(x_1v_1,\dots,x_{j-1}v_{j-1},Y,y_{j+1}v_{j+1},\dots,y_kv_k)
\]
in $\mathcal{P}_D(M)$, and $F_j(y_jv_j)\neq0$.
\Cref{lem:escapepoly} now gives $x_j\in A^{m}$ with $F_j(x_jv_j)\neq0$, which is the same statement with $j+1$ in place of $j$.
After $k$ steps we obtain $F(x_1v_1,\dots,x_kv_k)\neq0$.
\end{proof}

\begin{remark}\label{rem:certificate}
Here is how we will use escape.
Let $M$ and $v$ be as in \Cref{lem:escapepoly}, and consider some property \cond{P} of elements of $G$.
A \emph{certificate} for \cond{P} at a \emph{witness} $y\in G$ is a polynomial $F\in\mathcal{P}_D(M)$ such that $F(yv)\neq0$ and every $x\in G$ with $F(xv)\neq0$ has property \cond{P}.
\Cref{lem:escapepoly} then gives some $x\in A^{m}$ with $m<(\dim M+1)^{D}$ which has the property.
So a certificate of degree independent of $n$, on a module of dimension polynomial in $n$, yields a short word with property \cond{P}.
The same holds for tuples of elements of $G$ and polynomials on $M^k$ of degree at most $D$ in each copy of $M$, by \Cref{lem:escapeslots}.
\end{remark}

\section{Conjugates of an element of bounded support}\label{sec:conjugates}

Let us now return to the situation of \Cref{thm:main}, where $G=\SL_n(\F_q)$ and $h\in G$ has support $s$. 
In all regimes we manufacture a transvection from a few conjugates of $h$.
In this section, we record all the relevant information that we shall need about a few conjugates of $h$ in a single matrix, the \emph{Gram matrix} of the tuple.
Its size depends only on $s$ and not on $n$.

Since \Cref{sec:large,sec:fq} also need the results over extensions of $\F_p$, we work in this section over an arbitrary field $\F$, and $V$ is an $n$-dimensional vector space over $\F$.

\subsection{Factoring through the image}
Let $h=1+\theta\in\GL(V)$ have support $s$, so that $\im\theta$ has dimension $s$.
Fix an isomorphism $\alpha\colon\im\theta\to\F^{s}$.
The map $\theta$ is the composite of the surjection $V\to\im\theta$, $w\mapsto\theta w$, and the inclusion $\im\theta\to V$.
Let $\pi\colon V\to\F^{s}$ be the surjection followed by $\alpha$, and let $\iota\colon\F^{s}\to V$ be $\alpha^{-1}$ followed by the inclusion, as in the commutative diagram
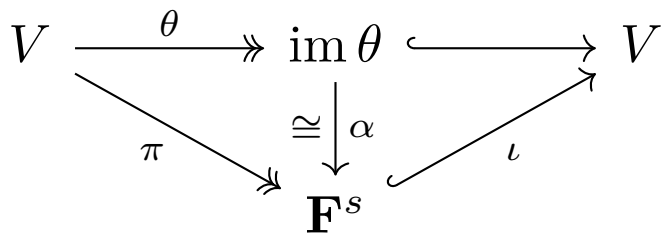
\[
\begin{tikzcd}[column sep=large]
  V \arrow[r,two heads,"\theta"] \arrow[dr,two heads,"\pi"'] & \im\theta \arrow[r,hook] \arrow[d,"\alpha","\cong"'] & V \\
  & \F^{s} \arrow[ur,hook,"\iota"'] &
\end{tikzcd}
\]
Then $\theta=\iota\pi$, where $\iota$ is injective with image $\im\theta$ and $\pi$ is surjective with kernel $\ker\theta$.

The $s\times s$ matrix $\pi\iota$ is the matrix of $\theta|_{\im\theta}$ after identifying $\im\theta$ with $\F^{s}$ by $\alpha$, since $\theta\iota=\iota(\pi\iota)$.
It will appear repeatedly, and we note that $1+\pi\iota$ is invertible, because $\det(1+\pi\iota)=\det(1+\iota\pi)=\det h$ by Sylvester's determinant identity.

\subsection{Conjugates as an orbit in a module}
Conjugating $\theta$ by $x\in\GL(V)$ conjugates the factorization as $x\theta x^{-1}=(x\iota)(\pi x^{-1})$.
To record this linearly, let
\[
  \mathcal{M}=\Hom(\F^{s},V)\oplus\Hom(V,\F^{s}),
  \qquad
  x\cdot(a,b)=(xa,bx^{-1}),
\]
and put $v=(\iota,\pi)\in \mathcal{M}$, so that $x\cdot v=(x\iota,\pi x^{-1})$.
A conjugate of $\theta$ is thus recorded by a point of the orbit of $v$, whose two components are linear in the entries of $x$ and of $x^{-1}$ respectively.
For $\F=\F_q$ and $x\in G$, the space $\mathcal{M}$ is an $\F_q[G]$-module of dimension $2ns$, and this is the module to which we will apply escape in all cases.

\subsection{The Gram matrix}\label{sec:gram}
Let $x_1,\dots,x_k\in\GL(V)$, and for each $i$ put
\[
  (\iota_i,\pi_i) = x_i \cdot v = (x_i \iota,\pi x_i^{-1}) \in \mathcal{M},
  \qquad
  \theta_i=x_i\theta x_i^{-1}=\iota_i\pi_i,
  \qquad
  h_i=1+\theta_i.
\]
We now record how each conjugate sees the image of the other conjugates.
The \emph{Gram matrix} of the tuple $(x_1,\dots,x_k)$ is the $ks\times ks$ matrix $\Gamma$ whose $s\times s$ blocks are
\[
  \Gamma_{ij}=\pi_i\iota_j=\pi x_i^{-1}x_j\iota
  \qquad (1\leq i,j\leq k).
\]
The diagonal blocks $\Gamma_{ii}=\pi\iota$ do not depend on the $x_i$, and an off-diagonal block $\Gamma_{ij}=(\pi x_i^{-1})(x_j\iota)$ is linear in the second component of $x_i\cdot v$ and linear in the first component of $x_j\cdot v$.
For example, for $k=2$, $x_1=1$ and $x_2=x$, the conjugates are $h$ and $xhx^{-1}$, and the Gram matrix is
\begin{equation} \label{eq:gram2}
  \Gamma=\begin{pmatrix}\pi\iota&\pi x\iota\\ \pi x^{-1}\iota&\pi\iota\end{pmatrix}.
\end{equation}
This matrix encodes everything we need about the tuple, namely three things, which we treat in turn in the next three subsections.
We keep this notation for the rest of the section.

\subsection{Products of two conjugates}\label{sec:gramproducts}
The product of two conjugates factors through a single $s \times s$ block of the Gram matrix, and this block also sees how the image of one conjugate meets the kernel of the other.

\begin{lemma}\label{lem:gram}
Let $x_1,\dots,x_k\in\GL(V)$ with Gram matrix $\Gamma$.
For all $i,j$ we have $\theta_i\theta_j=\iota_i\Gamma_{ij}\pi_j$, and
\[
  \rank\Gamma_{ij}=\rank(\theta_i\theta_j)=s-\dim(\im\theta_j\cap\ker\theta_i).
\]
In particular, $\Gamma_{ij}=0$ if and only if $\im\theta_j\leq\ker\theta_i$.
\end{lemma}

\begin{proof}
We have $\theta_i\theta_j=\iota_i\pi_i\iota_j\pi_j=\iota_i\Gamma_{ij}\pi_j$, and as $\iota_i$ is injective and $\pi_j$ is surjective, its rank is that of $\Gamma_{ij}$.
The image of $\theta_i\theta_j$ is $\theta_i(\im\theta_j)$, whose dimension is $\dim\im\theta_j-\dim(\im\theta_j\cap\ker\theta_i)=s-\dim(\im\theta_j\cap\ker\theta_i)$.
\end{proof}

\subsection{The span of the images}\label{sec:gramspan}
Write the Gram matrix as a product of the maps $\boldsymbol\iota\colon\F^{ks}\to V$ and $\boldsymbol\pi\colon V\to\F^{ks}$ given by
\[
  \boldsymbol\iota(u_1,\dots,u_k)=\iota_1u_1+\dots+\iota_ku_k
  \quad\text{and}\quad
  \boldsymbol\pi(v)=(\pi_1v,\dots,\pi_kv),
\]
so that $\Gamma=\boldsymbol\pi\boldsymbol\iota$.
The image of $\boldsymbol\iota$ is the span of the images of the conjugates, and the kernel of $\boldsymbol\pi$ is their common kernel, namely
\[
  U=\im\theta_1+\dots+\im\theta_k
  \quad\text{and}\quad
  W=\ker\theta_1\cap\dots\cap\ker\theta_k.
\]
We say that the tuple of conjugates $(h_1,\dots,h_k)$ is in \emph{block position} if $V=U\oplus W$, and we then call $U$ the \emph{block} and $W$ the \emph{co-block} of the tuple.
Each conjugate preserves $U$ and fixes $W$ pointwise, so in block position the conjugates act on $U$ and trivially on the complement $W$.
We now show that such a position is recorded in the rank of $\Gamma$.

\begin{lemma}\label{lem:gramrank}
Let $x_1,\dots,x_k\in\GL(V)$ with Gram matrix $\Gamma$, and let $U$ and $W$ be as above.
Then $\rank\Gamma=\dim U-\dim(U\cap W)$.
In particular, $\Gamma$ is invertible if and only if the tuple is in block position with a block of dimension $ks$.
\end{lemma}

\begin{proof}
The rank of $\Gamma=\boldsymbol\pi\boldsymbol\iota$ is the dimension of $\boldsymbol\pi(U)$, which is $\dim U-\dim(U\cap W)$.
If $\Gamma$ is invertible, then $ks=\rank\Gamma\leq\dim U\leq ks$, so $\dim U=ks$ and $U\cap W=0$.
Moreover $\boldsymbol\pi$ has rank $ks$, so $\dim W=n-ks$, and therefore $V=U\oplus W$.
Conversely, if $\dim U=ks$ and $U\cap W=0$, then $\rank\Gamma=ks$.
\end{proof}

\subsection{The group generated}\label{sec:gramgroup}
When $\Gamma$ is invertible, the Gram matrix also describes the group generated by the conjugates.
For $1\leq j\leq k$ let $E_j$ be the $ks\times ks$ matrix which is the identity in the diagonal block $(j,j)$ and zero elsewhere, and let $E_j'$ be the $ks\times ks$ matrix which is $(1+\pi\iota)^{-1}$ in the diagonal block $(j,j)$ and zero elsewhere.

\begin{lemma}\label{lem:gramaction}
Let $x_1,\dots,x_k\in\GL(V)$ with Gram matrix $\Gamma$.
For each $j$ we have $h_j\boldsymbol\iota=\boldsymbol\iota(1+E_j\Gamma)$, and the matrix $1+E_j\Gamma$ is invertible with inverse $1-E_j'\Gamma$.
\end{lemma}

\begin{proof}
For all $i$ and $j$ we have $\theta_j\iota_i=\iota_j\pi_j\iota_i=\iota_j\Gamma_{ji}$, which says that $\theta_j\boldsymbol\iota=\boldsymbol\iota E_j\Gamma$, and hence $h_j\boldsymbol\iota=\boldsymbol\iota(1+E_j\Gamma)$.
For the inverse, the product $E_j\Gamma E_j'$ is zero outside the block $(j,j)$, where it equals $\Gamma_{jj}(1+\pi\iota)^{-1}=\pi\iota(1+\pi\iota)^{-1}=1-(1+\pi\iota)^{-1}$, so $E_j\Gamma E_j'=E_j-E_j'$.
Therefore
\[
  (1+E_j\Gamma)(1-E_j'\Gamma)=1+E_j\Gamma-E_j'\Gamma-(E_j-E_j')\Gamma=1,
\]
proving the claim.
\end{proof}

\begin{lemma}\label{lem:gramgroup}
Let $x_1,\dots,x_k\in\GL(V)$, and suppose that their Gram matrix $\Gamma$ is invertible.
Then $\boldsymbol\iota$ is an isomorphism of $\F^{ks}$ onto $U$, each $h_j$ preserves $U$ and fixes $W$ pointwise, and after identifying $U$ with $\F^{ks}$ by $\boldsymbol\iota$ we have $h_j|_U=1+E_j\Gamma$.
Consequently, restriction to $U$ is an isomorphism of $\langle h_1,\dots,h_k\rangle$ onto the subgroup $\langle 1+E_1\Gamma,\dots,1+E_k\Gamma\rangle$ of $\GL_{ks}(\F)$.
\end{lemma}

\begin{proof}
As $\rank\Gamma\leq\rank\boldsymbol\iota\leq ks$, the map $\boldsymbol\iota$ is injective, so it is an isomorphism onto its image $U$.
By the previous lemma, $h_j$ maps $U$ into $U$ with matrix $1+E_j\Gamma$ under this identification.
The subspace $W$ lies in $\ker\theta_j$, so $h_j$ fixes it pointwise.
Hence every element of $\langle h_1,\dots,h_k\rangle$ preserves $U$ and fixes $W$ pointwise, and since $V=U\oplus W$ by \Cref{lem:gramrank}, it is determined by its restriction to $U$.
So restriction to $U$ is an injective homomorphism, whose image is generated by the matrices $1+E_j\Gamma$.
\end{proof}

\section{Small fields}\label{sec:bounded}

In this section we prove \Cref{thm:fixedp}, the case of small fields.
Let $q$ be any prime power, let $V=\F_q^n$ and $G=\SL(V)$, and let $A$ be a symmetric generating set of $G$.

\subsection{The commutator trick}
Let $h\in A$ be an element of support $s$.
As explained in \Cref{sec:introsmall}, we look for a short word $x$ such that the commutator $[h,xhx^{-1}]$ is a transvection, so that \Cref{thm:halasi} applies.

Write $h=1+\theta$.
For $x\in G$ we have $xhx^{-1} = 1+\theta'$ with $\theta'=x\theta x^{-1}$. 
The support of the commutator $[h,xhx^{-1}]$ can be read off from the Lie bracket.

\begin{lemma}\label{lem:commutator}
Let $h=1+\theta$ and $h'=1+\theta'$ be elements of $\GL(V)$.
Then $\supp[h,h']=\rank(\theta\theta'-\theta'\theta)$.
In particular, if $\theta\theta'=0$ and $\rank(\theta'\theta)=1$, then $[h,h']$ is a transvection of $\SL(V)$.
\end{lemma}

\begin{proof}
We have $[h,h']-1=(hh'-h'h)h^{-1}h'^{-1}$, and expanding gives $hh'-h'h=\theta\theta'-\theta'\theta$.
Since $h^{-1}h'^{-1}$ is invertible, the rank of $[h,h']-1$ is the rank of $\theta\theta'-\theta'\theta$.
Under the two conditions of the last assertion, $\theta\theta'-\theta'\theta=-\theta'\theta$ has rank one, so $[h,h']$ has support one.
Being a commutator, it lies in $\SL(V)$, and an element of $\SL(V)$ of support one is a transvection.
\end{proof}

The two conditions in the lemma are sufficient for the commutator to be a transvection, but not necessary.\footnote{For instance, the conjugates $\theta=E_{12}+E_{23}+E_{45}$ and $\theta'=E_{12}+E_{23}+E_{56}$ satisfy $\theta\theta'=E_{13}+E_{46}$ and $\theta'\theta=E_{13}$, while $\theta\theta'-\theta'\theta=E_{46}$.}
We nevertheless work with these two conditions rather than with the rank of the Lie bracket.
Each of them is recorded in a single block of the Gram matrix (see \Cref{rem:split}), and, as we will see in \Cref{lem:witness}, they are easy to meet.
For $s=1$, when $h$ and $h'$ are transvections, the two conditions say that $(h,h')$ is a one-way edge of Halasi's transvection graph \cite[\S2]{Halasi}, a key ingredient in his proof of \Cref{thm:halasi}.
We thus wish to find a short word $x$ such that $\theta'=x\theta x^{-1}$ satisfies
\begin{equation} \label{eq:x-theta-conditions}
  \theta\theta'=0
  \quad\text{and}\quad
  \rank(\theta'\theta)=1.
\end{equation}

\subsection{Escaping into a closed set}\label{sec:closedopen}
Escape moves a point \emph{out of} a proper closed subvariety, whereas the conditions \eqref{eq:x-theta-conditions} ask $x$ to lie \emph{in} one.
Indeed, the first is a system of equations, and the second asks that all $2\times2$ minors of a matrix vanish while some entry does not.
Over a finite field, however, closed sets are open, as long as we only look at $\F_q$-points.
Indeed, an element $t\in\F_q$ vanishes if and only if $1-t^{q-1}\neq0$, so a system of equations $f_1=\dots=f_r=0$ is the same as the single open condition
\[
  \prod_{i=1}^{r}\left(1-f_i^{q-1}\right)\neq0
\]
of degree at most $(q-1)\sum_i\deg f_i$.
The conditions \eqref{eq:x-theta-conditions} thus become open, at the price of increasing the degree of the defining polynomial.

This is where the naive approach runs into trouble.
For example, the condition $\theta\theta'=0$ consists of $n^2$ equations entrywise, so the polynomial above is a product of $n^2$ factors and its degree grows like $qn^2$.
\Cref{lem:escapepoly} would then give words of length $n^{O(qn^2)}$, far from polynomial in $n$.
We have to cut the number of equations in \eqref{eq:x-theta-conditions} down to a number independent of $n$.

\subsection{Compressing the conditions}
We can resolve the problem of the growing number of equations using the factorization $\theta=\iota\pi$ of \Cref{sec:conjugates}. We take $\F=\F_q$ and the Gram matrix $\Gamma$ of the pair $(1,x)$, see \eqref{eq:gram2}.
By \Cref{lem:gram}, its two off-diagonal blocks record exactly the ranks of the two products, as $\rank(\theta\theta')=\rank(\pi x\iota)$ and $\rank(\theta'\theta)=\rank(\pi x^{-1}\iota)$.
So the conditions \eqref{eq:x-theta-conditions} read
\begin{equation}\label{eq:compress}
  \pi x\iota=0
  \quad\text{and}\quad
  \rank(\pi x^{-1}\iota)=1,
\end{equation}
and by \Cref{lem:commutator} they make $[h,xhx^{-1}]$ a transvection.

The $n^2$ equations $\theta\theta'=0$ thus shrink to the $s^2$ equations $\pi x\iota=0$, and the rank of the $n\times n$ matrix $\theta'\theta$ becomes the rank of the $s\times s$ matrix $\pi x^{-1}\iota$.

\begin{remark}\label{rem:split}
The compression is the reason for splitting the bracket into two products.
Each of $\theta\theta'$ and $\theta'\theta$ is recorded in a single block of $\Gamma$, by \Cref{lem:gram}.
The bracket $\theta\theta'-\theta'\theta$ is not.
With the maps $\boldsymbol\iota$ and $\boldsymbol\pi$ of \Cref{sec:gramspan} for the pair $(1,x)$, it factors as
\[
  \theta\theta'-\theta'\theta
  =
  \boldsymbol\iota
  \begin{pmatrix}0&\Gamma_{12}\\ -\Gamma_{21}&0\end{pmatrix}
  \boldsymbol\pi,
\]
but its rank need not be that of the middle factor.
For instance, for $x=1$ the bracket vanishes while the middle factor has rank $2\rank(\theta^2)$.
\end{remark}

\subsection{Escape: the certificate}
We now set up escape, in the form of \Cref{lem:escapepoly}, for the $G$-module $\mathcal{M}$ of \Cref{sec:conjugates} of dimension $2ns$ and its point $v=(\iota,\pi)$.
In the language of \Cref{rem:certificate}, we require a witness $y\in G$ and a certificate for the conditions \eqref{eq:compress} at $y$, of degree independent of $n$.

Let us first construct the certificate.
In fact, our certificate will be built from the witness, so we construct it assuming that a witness exists, and then actually produce one in the following subsection.

\begin{lemma}\label{lem:polynomialp}
Let $y\in G$ satisfy \eqref{eq:compress}.
Then there is a certificate $F\in\mathcal{P}_{2qs^2}(\mathcal{M})$ for \eqref{eq:compress} at $y$, that is, $F(y\cdot v)\neq0$ and every $x\in G$ with $F(x\cdot v)\neq0$ satisfies \eqref{eq:compress}.
\end{lemma}

\begin{proof}
Put $c=\pi y^{-1}\iota$, a matrix of rank one, and for $(a,b)\in \mathcal{M}$ let
\[
  F(a,b)=\prod_{i,j}\left(1-(\pi a)_{ij}^{q-1}\right)\cdot\prod_{i,j}\left(1-(b\iota-c)_{ij}^{q-1}\right),
\]
of degree at most $2(q-1)s^2\leq2qs^2$.
Each factor is $1$ where the corresponding entry vanishes and $0$ otherwise, so $F(x\cdot v)\neq0$ says precisely that $\pi x\iota=0$ and $\pi x^{-1}\iota=c$.
In particular $F(y\cdot v)=1$, and every $x$ with $F(x\cdot v)\neq0$ satisfies \eqref{eq:compress}, since $c$ has rank one.
\end{proof}

\subsection{Escape: the witness}\label{sec:witnessp}
It remains to find a witness, that is, an element $y\in G$ satisfying \eqref{eq:compress}.
By \Cref{lem:gram} applied to the pair $(1,y)$, the conditions \eqref{eq:compress} only depend on how the image and the kernel of the conjugate $\theta'=y\theta y^{-1}$ sit relative to those of $\theta$, namely they say that
\begin{equation}\label{eq:witnesscond}
  \im\theta'\leq\ker\theta
  \quad\text{and}\quad
  \dim(\im\theta\cap\ker\theta')=s-1.
\end{equation}
So a witness is a conjugate of $\theta$ whose image and kernel are in a prescribed position, and such a conjugate can be constructed by hand.

Let $I, K \leq V$ be any subspaces of dimensions $s$ and $n-s$ respectively, with $\dim(I\cap K)= \delta$.
Then there is a basis $b_1,\dots,b_n$ of $V$ such that
\begin{equation}\label{eq:adapted}
  I\cap K=\langle b_1,\dots,b_\delta\rangle,\quad
  I=\langle b_1,\dots,b_s\rangle,\quad
  K=\langle b_1,\dots,b_\delta,b_{s+1},\dots,b_{n-\delta}\rangle.
\end{equation}
The shape of \eqref{eq:adapted} depends only on $n$, $s$ and $\delta$.
So if $(I',K')$ is another such pair, with a basis $b_1',\dots,b_n'$ as in \eqref{eq:adapted}, then the element $x\in\GL(V)$ with $xb_i=b_i'$ maps $I$ onto $I'$ and $K$ onto $K'$.
Replacing $b_1'$ by $(\det x)^{-1}b_1'$ does not change the spans in \eqref{eq:adapted} and makes $\det x=1$.
Hence $\SL(V)$ acts transitively on the pairs of subspaces $(I,K)$ with $\dim I=s$, $\dim K=n-s$ and $\dim(I\cap K)=\delta$.

Now put $I=\im\theta$, $K=\ker\theta$ and $\delta=\dim(I\cap K)$.
As $\im(x\theta x^{-1})=xI$ and $\ker(x\theta x^{-1})=xK$, transitivity says that a conjugate $\theta'$ of $\theta$ by $\SL(V)$ can have any image $I'$ and kernel $K'$ with $\dim I'=s$, $\dim K'=n-s$ and $\dim(I'\cap K')=\delta$.
Combined with \eqref{eq:witnesscond}, a witness therefore exists as soon as there are subspaces $I',K'\leq V$ with
\begin{equation}\label{eq:witnesssubspaces}
  \begin{gathered}
    \dim I'=s,\qquad
    \dim K'=n-s,\qquad
    \dim(I'\cap K')=\delta,\\
    I'\leq K,\qquad
    \dim(I\cap K')=s-1.
  \end{gathered}
\end{equation}
The first three conditions make $I'$ and $K'$ the image and the kernel of a conjugate $\theta'$ of $\theta$, and the last two are the conditions \eqref{eq:witnesscond} on $\theta'$.

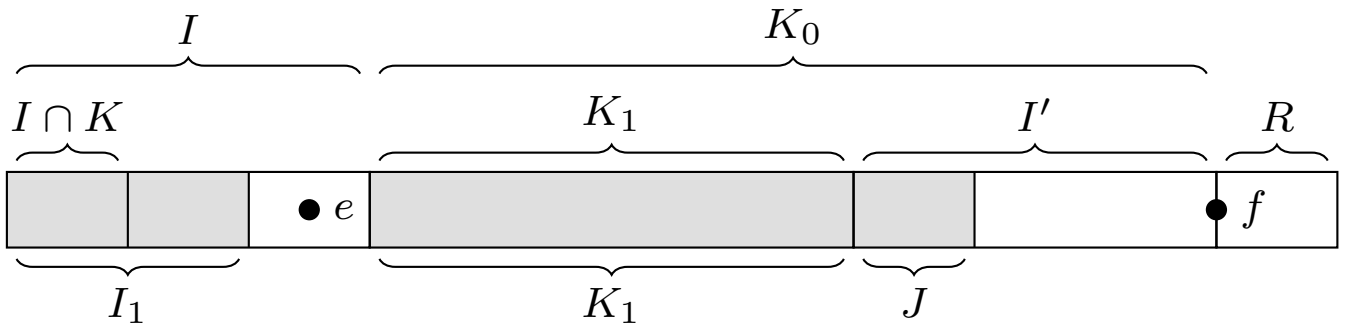
\begin{figure}[t]
\centering
\begin{tikzpicture}[x=0.8cm,y=0.5cm,font=\footnotesize,brace/.style={decorate,decoration={brace,amplitude=3pt}}]
  \fill[gray!25] (0,0) rectangle (2,1);
  \fill[gray!25] (3,0) rectangle (7,1);
  \fill[gray!25] (7,0) rectangle (8,1);
  \draw (0,0) rectangle (3,1);
  \draw (3,0) rectangle (7,1);
  \draw (7,0) rectangle (10,1);
  \draw (10,0) rectangle (11,1);
  \draw (1,0) -- (1,1);
  \foreach \x in {2,8} \draw (\x,0) -- (\x,1);
  \fill (2.5,0.5) circle (2pt) node[right=1pt] {$e$};
  \fill (10,0.5) circle (2pt) node[right=1pt] {$f$};
  \draw[brace] (0.08,1.15) -- node[above=2pt] {$I\cap K$} (0.92,1.15);
  \draw[brace] (3.08,1.15) -- node[above=2pt] {$K_1$} (6.92,1.15);
  \draw[brace] (7.08,1.15) -- node[above=2pt] {$I'$} (9.92,1.15);
  \draw[brace] (10.08,1.15) -- node[above=2pt] {$R$} (10.92,1.15);
  \draw[brace] (0.08,2.3) -- node[above=2pt] {$I$} (2.92,2.3);
  \draw[brace] (3.08,2.3) -- node[above=2pt] {$K_0$} (9.92,2.3);
  \draw[brace] (1.92,-0.15) -- node[below=2pt] {$I_1$} (0.08,-0.15);
  \draw[brace] (6.92,-0.15) -- node[below=2pt] {$K_1$} (3.08,-0.15);
  \draw[brace] (7.92,-0.15) -- node[below=2pt] {$J$} (7.08,-0.15);
\end{tikzpicture}
\caption{The decomposition $V=I\oplus K_1\oplus I'\oplus R$ in the proof of \Cref{lem:witness}, where $K'$ is spanned by the shaded parts and $e+f$.}\label{fig:witness}
\end{figure}

\begin{lemma}\label{lem:witness}
If $n\geq3s$, then there are subspaces $I',K'$ satisfying \eqref{eq:witnesssubspaces}.
\end{lemma}

\begin{proof}
We refer to \Cref{fig:witness} for the construction.
Write $K=(I\cap K)\oplus K_0$, so that $I+K=I\oplus K_0$, and let $R$ be a complement of $I+K$ in $V$.
Then $\dim K_0=n-s-\delta\geq s$, as $n\geq3s$ and $\delta\leq s$, and $\dim R=\delta$.
Choose $I'\leq K_0$ of dimension $s$ and a complement $K_1$ of $I'$ in $K_0$, so that
\[
  V=I\oplus K_1\oplus I'\oplus R.
\]
Choose further a hyperplane $I_1$ of $I$, a subspace $J\leq I'$ of dimension $\delta$, and vectors $e\in I\setminus I_1$, $f\in(I'\oplus R)\setminus J$.\footnote{Such vectors exist since $s\geq1$ and $\dim(I'\oplus R)=s+\delta>\delta$.}
Put $K'=I_1+J+K_1+\langle e+f\rangle$.
Then $I'\leq K_0\leq K$ and $\dim I'=s$.
A vector $u+j+k+c(e+f)$ of $K'$, with $u\in I_1$, $j\in J$, $k\in K_1$ and $c\in\F_q$, has component $u+ce$ in $I$, $k$ in $K_1$ and $j+cf$ in $I'\oplus R$.
As $e\notin I_1$, the first component vanishes only if $c=0$ and $u=0$.
Hence the sum defining $K'$ is direct, so $\dim K'=(s-1)+(n-2s-\delta)+\delta+1=n-s$, and $I'\cap K'=J$, of dimension $\delta$.
As $f\notin J$, the last component vanishes only if $c=0$ and $j=0$, and hence $I\cap K'=I_1$, of dimension $s-1$.
\end{proof}

\subsection{A short transvection and the small-field case}
Escape for polynomial conditions now turns the certificate and the witness into a short transvection.

\begin{proposition}\label{prop:shortp}
Let $q$ be any prime power, let $s\geq1$, and let $n\geq3s$.
Let $A$ be a symmetric generating set of $G=\SL_n(\F_q)$ containing an element $h$ of support $s$.
Then $A^{m}$ contains a transvection for some $m\leq4n^{4qs^2}$.
\end{proposition}

\begin{proof}
By \Cref{lem:witness}, transitivity and \eqref{eq:witnesscond}, there is a witness $y\in G$ satisfying \eqref{eq:compress}, so \Cref{lem:polynomialp} provides $F$ with $F(y\cdot v)\neq0$.
\Cref{lem:escapepoly}, applied to the module $\mathcal{M}$ of dimension $2ns$, now produces $x\in A^{k}$ with $k<(2ns+1)^{2qs^2}$ and $F(x\cdot v)\neq0$, so $x$ satisfies \eqref{eq:compress} and $[h,xhx^{-1}]$ is a transvection by \Cref{lem:commutator}.
Since $A$ is symmetric, $h^{\pm1}\in A$ and $xh^{\pm1}x^{-1}\in A^{2k+1}$, so the commutator lies in $A^{4k+4}$.
Finally $k<(2ns+1)^{2qs^2}\leq n^{4qs^2}$, since $2ns+1\leq n^2$ for $n\geq3s\geq3$.
\end{proof}

We can now deduce the small-field case of our main theorem.

\begin{proof}[Proof of \Cref{thm:fixedp}]
As explained in \Cref{sec:guide}, we may assume that $A$ contains an element of support $s$, so that $n\geq2$.
If $n<3s$, then 
\[
  \diam(G,A)<|G|<q^{n^2}\leq n^{qn^2}\leq n^{9qs^2}
\]
since $q\leq2^q\leq n^q$.
Otherwise $n\geq3s$, and by \Cref{prop:shortp} the set $X=A^{m}$ contains a transvection for some $m\leq4n^{4qs^2}$.
The set $X$ is symmetric and generates $G$, so \Cref{thm:halasi} gives $\diam(G,X)\leq(n\log q)^{O(1)}$.
It follows from \eqref{eq:reduction} that
\[
  \diam(G,A)
  \leq m\cdot\diam(G,X)
  \leq n^{4qs^2+O(1+\log\log q)},
\]
using $n\geq2$ in the last step.
So the exponent is $9qs^2$ if $n<3s$, and $4qs^2+O(1+\log\log q)$ otherwise, with $\log\log q\leq q$.
In both cases the exponent is $O(qs^2)$.
\end{proof}

\section{Large prime fields}\label{sec:large}

In this section we prove \Cref{thm:largep} for prime fields $\F_p$ with $p$ large enough in terms of $s$, with explicit constants, and \Cref{sec:fq} extends it to arbitrary finite fields.
So here $V=\F_p^n$ for a prime $p$, $G=\SL(V)$, and $A$ is a symmetric generating set of $G$ containing an element $h$ of support $s$.
Throughout the section we put $N=3s$ and assume that $p>N$.

We follow the strategy of \Cref{sec:introlarge}.
Consider three conjugates $h_i=x_ihx_i^{-1}=1+\theta_i$ of $h$ with $x_i\in G$, and suppose that they are in block position, in the sense of \Cref{sec:gramspan}, with a block $U$ of dimension $N$.
By \Cref{lem:gramgroup}, they act on $U$ and trivially on the co-block, so the group they generate is a subgroup of $\SL(U)$.
If it is all of $\SL(U)$, then the bounded-rank case of Babai's conjecture writes a transvection of $U$ as a short word in them.

\subsection{Full triples}\label{sec:full}

We first express, in terms of the Gram matrix of the triple, conditions which guarantee that the triple generates $\SL(U)$.
Let $\F$ be any field of characteristic $p$, let $h\in\SL_n(\F)$ have support $s$, factored as $h-1=\iota\pi$ as in \Cref{sec:conjugates}, and let $x_1,x_2,x_3\in\GL_n(\F)$.
Let $\Gamma$ be the Gram matrix of $(x_1,x_2,x_3)$, an $N\times N$ matrix over $\F$, and put
\[
  \hh_j=1+E_j\Gamma
  \qquad(j=1,2,3),
\]
which is invertible with inverse $1-E_j'\Gamma$ by \Cref{lem:gramaction}, and lies in $\SL_N(\F)$ since $\det\hh_j=\det(1+\pi\iota)=\det h=1$.
Let
\[
H=\langle\hh_1,\hh_2,\hh_3\rangle\leq\SL_N(\F).
\]

We express these conditions through the adjoint representation of $H$ on the Lie algebra $\slie_N(\F)$ of trace-zero matrices by $\Ad(g)Z=gZg^{-1}$.
We shall see in the next subsection that over $\F_p$ with $p\geq N+3$, the group $H$ is the full $\SL_N(\F_p)$ as soon as $\Ad(H)$ acts absolutely irreducibly on $\slie_N(\F_p)$\footnote{That is, irreducibly after extending scalars to an algebraic closure of $\F$.} and $H$ has more than $J_N=N\cdot J(N)$ elements, where $J(N)$ is the constant of Jordan's theorem recalled in \Cref{sec:identification}.
These two properties of $H$, together with the invertibility of $\Gamma$, are therefore the conditions we impose.
We call the triple of conjugates $h_i=x_ihx_i^{-1}$ \emph{full} if
\begin{itemize}
  \item[\cond{F1}] $\Gamma$ is invertible,
  \item[\cond{F2}] $\Ad(H)$ acts absolutely irreducibly on $\slie_N(\F)$, and
  \item[\cond{F3}] $|H|>J_N$.
\end{itemize}
All three are conditions on the single $N\times N$ matrix $\Gamma$, since the $\hh_j=1+E_j\Gamma$, and hence $H$, are determined by $\Gamma$.
Here is what they mean.
By \Cref{lem:gramrank}, \cond{F1} says that the triple is in block position with a block $U$ of dimension $N$.
Then by \Cref{lem:gramgroup}, the $\hh_j$ are the matrices of the $h_j|_U$ in a basis of $U$, and $H$ is isomorphic to the group generated by the triple.
So \cond{F2} says that this group acts absolutely irreducibly on $\slie(U)$, and \cond{F3} says that it is not too small.

\subsection{Full triples generate the block}\label{sec:identification}
Let us first show that full triples do what they are designed for, namely that they generate the full $\SL(U)$.
We treat the groups without and with elements of order $p$ separately, each with a theorem of Nori \cite{Nori}, which we recall here for our dimension $N=3s$.

The first theorem is a version of Jordan's theorem for subgroups of $\GL_N(\F_p)$, and handles groups without elements of order $p$.
Let $J(N)$ be the smallest integer such that every finite subgroup of $\GL_N(\C)$ has an abelian normal subgroup of index at most $J(N)$.
It exists by Jordan's theorem \cite{Jordan}, and $J(N)=(N+1)!$ for $N\geq71$ \cite[Thm.~A]{Collins}.
For a group $H$ we write $H^{+}$ for the subgroup generated by the elements of $H$ of order $p$.

\begin{theorem}[{\cite[Thm.~C, p.~270]{Nori}}]\label{thm:noriC}
Let $p>N$ and $H\leq\GL_N(\F_p)$.
Then $H$ has an abelian subgroup $\Lambda$ such that $\Lambda H^{+}$ is normal in $H$ and $|H:\Lambda H^{+}|\leq J(N)$.\footnote{Nori states the index bound as a constant $d(N)$ depending only on $N$.
His proof lifts a subgroup $H_1\leq H$ of order prime to $p$ with $H_1H^{+}=H$ to a finite subgroup of $\GL_N(\C)$ and applies Jordan's theorem to it, so one may take $d(N)=J(N)$.}
\end{theorem}

Here is how we deal with groups without elements of order $p$.

\begin{lemma}\label{lem:noorderp}
Let $p>N$, and let $H\leq\SL_N(\F_p)$ be a subgroup such that $\Ad(H)$ acts irreducibly on $\slie_N(\F_p)$.
If $H$ has no element of order $p$, then $|H|\leq J_N$.
\end{lemma}

\begin{proof}
As $H^{+}=1$, Nori's theorem gives an abelian normal subgroup $\Lambda\leq H$ of index at most $J(N)$.
Let us show that every element of $\Lambda$ is a scalar matrix.
The traceless parts $b-(\tr b/N)\cdot1$ of the elements $b\in\Lambda$ commute with each other, as $\Lambda$ is abelian, so they span a commutative subspace of $\slie_N(\F_p)$.
This subspace is $\Ad(H)$-invariant, as $\Lambda$ is normal in $H$ and conjugation preserves traces.
By irreducibility it is $0$ or all of $\slie_N(\F_p)$, and the latter is not commutative.
So every $b\in\Lambda$ is a scalar.
The scalars in $\SL_N(\F_p)$ form a group of order $\gcd(N,p-1)\leq N$, so $|\Lambda|\leq N$ and $|H|\leq N\cdot J(N)=J_N$.
\end{proof}

The second theorem identifies $H^{+}$ with $\Hh(\F_p)^{+}$, where $\Hh$ is the algebraic group generated by the one-parameter subgroups through the elements of order $p$ of $H$.
Nori proves this for $p$ larger than a constant depending on $N$, which is not effective, and we use the version of Guralnick, whose threshold on $p$ is explicit.\footnote{Guralnick's theorem holds in every dimension $d$ with the threshold $p\geq d+3$, except when $p=11$ and $d\in\{7,8\}$ or $p = 7$ and $d= 4$, which do not occur for $d=N$ as $N$ is a multiple of $3$.}

\begin{theorem}[{\cite[Thm.~B]{Nori}, \cite[Thm.~D]{Guralnick}}]\label{thm:guralnick}
Let $p\geq N+3$, and let $H\leq\GL_N(\F_p)$ have no nontrivial normal $p$-subgroups.
Let $\Hh\leq\GL_N(\Fb)$ be the connected algebraic subgroup generated by the one-parameter subgroups $t\mapsto\exp(t\log u)$ with $u\in H$ of order $p$.
Then $H^{+}=\Hh(\F_p)^{+}$.
\end{theorem}

Here, for an element $u\in\GL_N(\F_p)$ of order $p$, we have $(u-1)^p=u^p-1=0$, so $u-1$ is nilpotent and $(u-1)^N=0$, and as $p>N$ we may put
\[
  \log u=\sum_{i=1}^{N-1}\frac{(-1)^{i-1}}{i}(u-1)^{i}
  \quad\text{and}\quad
  \exp(t\log u)=\sum_{i=0}^{N-1}\frac{t^{i}}{i!}(\log u)^{i},
\]
where $\log u$ is again nilpotent, hence traceless, and nonzero as long as $u \neq 1$.
So $\exp(t\log u)$ is unipotent and lies in $\SL_N(\Fb)$ for every $t\in\Fb$.

We now deal with groups that do have elements of order $p$.

\begin{lemma}\label{lem:orderp}
Let $p\geq N+3$, and let $H\leq\SL_N(\F_p)$ be a subgroup such that $\Ad(H)$ acts irreducibly on $\slie_N(\F_p)$.
If $H$ has an element of order $p$, then $H=\SL_N(\F_p)$.
\end{lemma}

\begin{proof}
Suppose that $H$ has a nontrivial normal $p$-subgroup $P$.
Its fixed space $W'\leq\F_p^N$ is nonzero, proper, and $H$-invariant.
But then the matrices $Z\in\slie_N(\F_p)$ with $Z(\F_p^N)\leq W'$ and $Z(W')=0$ form a proper nonzero $\Ad(H)$-invariant subspace, which is impossible.
Thus Guralnick's theorem gives $H^{+}=\Hh(\F_p)^{+}$.

The span $\mathfrak{l}$ of the matrices $\log u$ with $u\in H$ of order $p$ is a nonzero subspace of $\slie_N(\F_p)$ that is invariant under $\Ad(H)$, as $\log(gug^{-1})=g(\log u)g^{-1}$. 
It follows from irreducibility that $\mathfrak{l}=\slie_N(\F_p)$.
Now $\Hh$ is a connected algebraic subgroup of $\SL_N(\Fb)$, and its Lie algebra contains the $\log u$, which are the tangent vectors at $1$ of its one-parameter subgroups, hence contains their $\Fb$-span $\slie_N(\Fb)$.
So $\dim\Hh\geq N^2-1$, which forces $\Hh=\SL_N(\Fb)$, and hence $H\supseteq H^{+}=\SL_N(\F_p)^{+}=\SL_N(\F_p)$, as $\SL_N(\F_p)$ is generated by transvections, which have order $p$.
\end{proof}

The previous two lemmas give the desired claim about full triples.

\begin{proposition}\label{prop:identification}
Let $p\geq N+3$, and let $(h_1,h_2,h_3)$ be a full triple in $G$.
Then $H=\SL_N(\F_p)$.
\end{proposition}

\begin{remark}\label{rem:F3}
There are two natural situations where condition \cond{F3} is not needed.
Let the triple satisfy \cond{F1} and \cond{F2}, and let $p\geq N+3$.
By \cond{F1} and \Cref{lem:gramgroup}, the group $H$ is isomorphic to the group generated by the triple, and $\hh_1$ has the same order as $h$.
If this order is divisible by $p$, then a power of $\hh_1$ has order $p$, and \Cref{lem:orderp} gives $H=\SL_N(\F_p)$.
If this order is larger than $J_N$, then \cond{F3} holds automatically.
So in both these cases \cond{F1} and \cond{F2} already give $H=\SL_N(\F_p)$.
\end{remark}

\begin{remark}\label{rem:F3needed}
Condition \cond{F3} cannot be dropped in general, even for very simple elements.
Let $s=2$, so that $N=6$, and let $h$ act as $-1$ on a plane and trivially on a complement.
Consider the group $\PSL_3(\F_4)$, whose Schur multiplier is $\Z/4\times\Z/12$, and let $H$ be the quotient of its universal central extension by a subgroup of the Schur multiplier with cyclic quotient of order $6$, a group of order $120960=2^7\cdot3^3\cdot5\cdot7$.
In \textsf{GAP} \cite{GAP,CTblLib}, where $H$ is \texttt{PerfectGroup(120960,2)}, one checks the following.
\begin{enumerate}
  \item $H$ has a faithful irreducible character $\chi$ of degree $6$ with values in $\Q(\sqrt{-3})$, such that $\chi\bar\chi-1$ is irreducible.
  \item The character $\chi$ takes the value $2$ on a class $C$ of involutions, and three elements of $C$ generate $H$.
\end{enumerate}
Let $p\equiv1\bmod 3$ with $p\geq13$.
Then $p\nmid|H|$, and reducing $\chi$ modulo a prime above $p$ gives a faithful representation $H\to\SL_6(\F_p)$ \cite[Thm.~9.14]{Isaacs}.
Its adjoint action on $\slie_6(\F_p)$, the complement of the scalars in $\F_p^6\otimes(\F_p^6)^*$, affords $\chi\bar\chi-1$ and is therefore absolutely irreducible.
The elements of $C$ are involutions of trace $2$, so they have eigenvalues $1,1,1,1,-1,-1$ and are conjugate to $h$.
So three conjugates of $h$ have block group $H$.
Since $H$ acts irreducibly on $\F_p^6$, their block is all of $\F_p^6$, so they satisfy \cond{F1}.
They satisfy \cond{F2} by the above, but \cond{F3} fails by \Cref{lem:noorderp}, as $H$ has order prime to $p$.
\end{remark}

\subsection{Escape: the certificate}\label{sec:certificate}
We now set up escape, in the form of \Cref{lem:escapeslots}, for the module $\mathcal{M}$ of \Cref{sec:conjugates} and the point $v=(\iota,\pi)$ in each of three copies of $\mathcal{M}$, corresponding to the three conjugates of $h$.
For a triple $\boldsymbol x=(x_1,x_2,x_3)$ of invertible matrices we write $\boldsymbol x\cdot v=(x_1\cdot v,x_2\cdot v,x_3\cdot v)\in \mathcal{M}^3$.
As in \Cref{rem:certificate}, escape needs a certificate and a witness, now for triples.
We thus require a polynomial on $\mathcal{M}^3$, of degree independent of $n$ in each copy of $\mathcal{M}$, whose nonvanishing at $\boldsymbol x\cdot v$ forces the triple $(x_ihx_i^{-1})$ to be full, and a triple at which it does not vanish.

As in the previous section, the polynomial is built from the witness.
So we fix a full triple $\boldsymbol y$ and construct such a polynomial at it, and then produce the witness in the next subsection.
The witness will first be found over a large field, so the construction has to work over every field of characteristic $p$.

\subsubsection{Witnesses and certificates}\label{sec:uniform}
Let us first adapt the notion of a certificate from \Cref{rem:certificate} to triples over arbitrary fields.
All our conditions on a triple are conditions on its Gram matrix.
So let \cond{P} be any property of $N\times N$ matrices over fields of characteristic $p$, and say that a triple of conjugates satisfies \cond{P} if its Gram matrix does.
Let $\F$ be a field of characteristic $p$, and let $h\in\SL_n(\F)$ have support $s$.
The Gram matrix depends not only on $h$ but also on the factorization $h-1=\iota\pi$ chosen in \Cref{sec:conjugates}.
All statements below about an element $h$ of support $s$ are meant for every choice of this factorization.
We call $\boldsymbol y\in\SL_n(\F)^3$ a \emph{witness} for \cond{P} over $\F$ if the triple $(y_ihy_i^{-1})$ satisfies \cond{P}.
A \emph{certificate} for \cond{P} at a witness $\boldsymbol y$ is a polynomial $F$ on $\mathcal{M}^3$ over $\F$ such that $F(\boldsymbol y\cdot v)\neq0$ and every $\boldsymbol x\in\SL_n(\F)^3$ with $F(\boldsymbol x\cdot v)\neq0$ is a witness for \cond{P} over $\F$.
We say that \cond{P} is \emph{uniformly certified in degree $D$} if for every field $\F$ of characteristic $p$, every $n\geq N$ and every $h\in\SL_n(\F)$ of support $s$, there is a certificate of degree at most $D$ in each copy of $\mathcal{M}$ at every witness for \cond{P} over $\F$.

In order to move witnesses between fields in the next subsection, we will need an invariance condition on \cond{P}.
A matrix over a field is also a matrix over every larger field, and we say that \cond{P} \emph{does not depend on the field} if a matrix satisfies \cond{P} over the smaller field if and only if it does over the larger one.
None of the three conditions \cond{F1}--\cond{F3} depends on the field.

\subsubsection{The Gram matrix in coordinates}
We now show that fullness is uniformly certified in degree independent of $n$.
Let $\F\supseteq\F_p$ be a field, and let $\boldsymbol y=(y_1,y_2,y_3)\in\SL_n(\F)^3$ be a witness for fullness over $\F$, so that the triple $(y_ihy_i^{-1})$ is full.
We certify the three conditions \cond{F1}--\cond{F3} one at a time, and then simply multiply the three certificates.
As in \Cref{lem:polynomialp}, the certificate will be a polynomial in the coordinates of $\boldsymbol x\cdot v\in \mathcal{M}^3$, so we first write the Gram matrix of a triple $\boldsymbol x$ in this form.
For any $Y=(Y_1,Y_2,Y_3)\in \mathcal{M}^3$ with $Y_j=(a_j,b_j)$, let $\Gamma(Y)$ be the $N\times N$ matrix with blocks
\[
  \Gamma_{ij}(Y)=
  \begin{cases}
    \pi\iota & \text{if } i=j,\\
    b_ia_j & \text{if } i\neq j,
  \end{cases}
\]
and put $\hh_j(Y)=1+E_j\Gamma(Y)$.
The proof of \Cref{lem:gramaction} only uses that the diagonal blocks are $\pi\iota$, so the same computation shows that $\hh_j(Y)$ is invertible with inverse $\hh_j(Y)^{-1}=1-E_j'\Gamma(Y)$.
The entries of both, like those of $\Gamma(Y)$, are polynomials on $\mathcal{M}^3$ of degree at most $1$ in each copy of $\mathcal{M}$.
Note that $\Gamma(\boldsymbol x \cdot v) = \Gamma$ is just the Gram matrix of $\boldsymbol x$, and $\hh_j(\boldsymbol x \cdot v)$ is the matrix $\hh_j$ of \Cref{sec:full}.
We now specify the certificates for the three conditions in turn.

\subsubsection{Condition \cond{F1}}
Let $f_1$ be the polynomial on $\mathcal{M}^3$ given by $f_1(Y)=\det\Gamma(Y)$.
In the coordinates $(a_i, b_i)$ of $Y_i$, only the entries in the $i$-th block row and the $i$-th block column of $\Gamma(Y)$ have positive degree, namely degree $1$.
A term of the determinant contains $s$ entries from each of these, so $f_1$ has degree at most $2s$ in each copy of $\mathcal{M}$.
We have $f_1(\boldsymbol y\cdot v)\neq0$, and $f_1(\boldsymbol x\cdot v)\neq0$ says precisely that the triple $(x_ihx_i^{-1})$ satisfies \cond{F1}.
Hence $f_1$ is a certificate for \cond{F1} of degree at most $2s$ in each copy of $\mathcal{M}$.

\subsubsection{Condition \cond{F2}}\label{sec:certificateF2}
By the Cayley--Hamilton theorem, the inverse of each $\Ad(\hh_j)$ is a polynomial in $\Ad(\hh_j)$, so the span of $\Ad(H)$ is the unital algebra $\mathcal{A}\subseteq\End(\slie_N(\F))$ generated by the three maps $\Ad(\hh_j)$.
By Burnside's irreducibility theorem, \cond{F2} therefore holds if and only if $\mathcal{A}=\End(\slie_N(\F))$.\footnote{Over $\overline{\F}$ the maps $\Ad(\hh_j)$ generate $\mathcal{A}\otimes\overline{\F}$, of the same dimension as $\mathcal{A}$. By Burnside's theorem, \cond{F2} gives $\mathcal{A}\otimes\overline{\F}=\End(\slie_N(\overline{\F}))$, hence $\mathcal{A}=\End(\slie_N(\F))$. Conversely, if $\mathcal{A}=\End(\slie_N(\F))$, then $\mathcal{A}\otimes\overline{\F}$ maps any nonzero vector of $\slie_N(\overline{\F})$ to any other, so \cond{F2} holds.}
This is a statement about the dimension of the span of finitely many products of the $\Ad(\hh_j)$, so it is an open condition.
Put $\hat N=(N^2-1)^2$, the dimension of $\End(\slie_N(\F))$.

To write this condition as a polynomial, let us first write the maps $\Ad(\hh_j)$ in coordinates.
We use the standard basis of $\slie_N(\F)$ consisting of $E_{kl}$ with $k\neq l$ and $E_{kk}-E_{NN}$ with $k<N$.
The coordinates of a traceless matrix in this basis are simply its entries in the positions $(k,l)\neq(N,N)$.
For $Y\in \mathcal{M}^3$, let $\alpha_j(Y)$ be the matrix in this basis of the endomorphism $Z\mapsto \hh_j(Y) Z \hh_j(Y)^{-1}$ of $\slie_N(\F)$, so that $\alpha_j(\boldsymbol x\cdot v)$ is the matrix of $\Ad(\hh_j)$.
Note that every entry of $\alpha_j(Y)$ has degree at most $2$ in each copy of $\mathcal{M}$.

Now we use the witness.
Put $\boldsymbol\alpha(Y)=(\alpha_1(Y),\alpha_2(Y),\alpha_3(Y))$.
By \cond{F2} for $\boldsymbol y$, the matrices $\alpha_j(\boldsymbol y\cdot v)$ generate $\End(\slie_N(\F))$ as a unital algebra.
Hence by \Cref{lem:spanning} there are monomials $w_1,\dots,w_{\hat N}$ of length less than $\hat N$ in three noncommuting variables such that the matrices $w_r(\boldsymbol\alpha(\boldsymbol y\cdot v))$ form a basis of $\End(\slie_N(\F))$.
Let $f_2(Y)$ be the determinant of the $\hat N\times\hat N$ matrix whose $r$-th column lists the entries of $w_r(\boldsymbol\alpha(Y))$.
The entries of $w_r(\boldsymbol\alpha(Y))$ have degree less than $2\hat N$ in each copy of $\mathcal{M}$, so $f_2$ has degree at most $2\hat N^{2}$ in each copy of $\mathcal{M}$, and $f_2(\boldsymbol y\cdot v)\neq0$.

Conversely, if $f_2(\boldsymbol x\cdot v)\neq0$, then the matrices $w_r(\boldsymbol\alpha(\boldsymbol x\cdot v))$ are $\hat N$ linearly independent elements of the algebra $\mathcal{A}$ of the triple $(x_ihx_i^{-1})$, so $\mathcal{A}=\End(\slie_N(\F))$ and the triple satisfies \cond{F2}.
Hence $f_2$ is a certificate for \cond{F2} of degree at most $2\hat N^{2}$ in each copy of $\mathcal{M}$.

\subsubsection{Condition \cond{F3}}

Here we rely on the following elementary observation.

\begin{lemma}\label{lem:words}
Let $S$ be a finite subset of a group, and let $J\geq1$.
Then $|\langle S\rangle|>J$ if and only if the products of at most $J$ factors from $S$ take at least $J+1$ distinct values.
\end{lemma}

\begin{proof}
Let $B_r$ be the set of products of at most $r$ factors from $S$, so that $\{1\}=B_0\subseteq B_1\subseteq\cdots\subseteq\langle S\rangle$.
If $|B_J|\geq J+1$, then clearly $|\langle S\rangle|>J$.
Conversely, as in the proof of \Cref{lem:spanning}, if $B_{r+1}=B_r$, then $B_rS\subseteq B_r$, so $B_r$ is a finite subsemigroup of $\langle S\rangle$ containing $S$, hence equal to $\langle S\rangle$.
So the sets $B_r$ increase strictly until they reach $\langle S\rangle$, and if $|\langle S\rangle|>J$, then $|B_J|\geq J+1$.
\end{proof}

We apply the lemma with the set of matrices $\hh_j(\boldsymbol y \cdot v)$ and $J=J_N$. 
By \cond{F3} for $\boldsymbol y$, there are monomials $w_0,\dots,w_{J_N}$ of length at most $J_N$ in three noncommuting variables such that the values $w_k(\boldsymbol{\hat h}(\boldsymbol y\cdot v))$ are pairwise distinct, where we have denoted $\boldsymbol{\hat h}(Y)=(\hh_1(Y),\hh_2(Y),\hh_3(Y))$.
For each pair $k<l$ let $f_{kl}(Y)$ be an entry of the matrix $w_k(\boldsymbol{\hat h}(Y))-w_l(\boldsymbol{\hat h}(Y))$ which is nonzero at $Y=\boldsymbol y\cdot v$, and let $f_3(Y)=\prod_{k<l}f_{kl}(Y)$.
It has $J_N(J_N+1)/2$ factors, each of degree at most $J_N$ in each copy of $\mathcal{M}$, so it has degree at most $J_N^2(J_N+1)/2\leq J_N^{3}$ in each copy of $\mathcal{M}$, and $f_3(\boldsymbol y\cdot v)\neq0$.

Conversely, if $f_3(\boldsymbol x\cdot v)\neq0$, then the matrices $w_k(\boldsymbol{\hat h}(\boldsymbol x\cdot v))$ are pairwise distinct, so the $\hh_j$ generate a group of order larger than $J_N$, and the triple $(x_ihx_i^{-1})$ satisfies \cond{F3}.
Hence $f_3$ is a certificate for \cond{F3} of degree at most $J_N^{3}$ in each copy of $\mathcal{M}$.

\subsubsection{The certificate}
We now put the three certificates together.
The product $F=f_1f_2f_3$ does not vanish at $\boldsymbol y\cdot v$, and its nonvanishing at $\boldsymbol x\cdot v$ gives \cond{F1}, \cond{F2} and \cond{F3} for the triple $(x_ihx_i^{-1})$.
So $F$ is a certificate for fullness at $\boldsymbol y$, of degree in each copy of $\mathcal{M}$ at most
\begin{equation}\label{eq:Ds}
  D(s)=2s+2\hat N^{2}+J_N^{3}=2s+2(9s^2-1)^4+27s^3J(3s)^3
  =
  \exp(O(s \log s)),
\end{equation}
since $s\geq2$.
Here the field $\F$, the dimension $n\geq N$, the element $h$ and the witness $\boldsymbol y$ were arbitrary, so we have shown the following.

\begin{proposition}\label{prop:certificate}
Fullness is uniformly certified in degree $D(s)$ of \eqref{eq:Ds}.
\end{proposition}

\begin{remark}\label{rem:D0}
In the two situations of \Cref{rem:F3}, condition \cond{F3} is not needed, so we will only ask for \cond{F1} and \cond{F2}.
The same argument with $f_1f_2$ in place of $f_1f_2f_3$ shows that the conjunction of \cond{F1} and \cond{F2} is uniformly certified in degree
\begin{equation}\label{eq:D0}
  D_0(s)=2s+2\hat N^{2}=2s+2(9s^2-1)^4,
\end{equation}
which is polynomial in $s$, unlike $D(s)$.
\end{remark}

\subsection{Escape: the witness}\label{sec:witness}
Full triples do exist, for every element of support $s$ and every large enough prime, and they can be found among conjugates by short words.
We get there in four steps.
We first find a full triple over a large algebraically closed field, using a theorem of Gerhardt on topological generation.
A counting argument brings it down to a finite field in dimension $N$.
We then move it into $G = \SL_n(\F_q)$, and escape finally moves it to conjugates by short words.
We shall reuse the last three steps in the next section, so we state them in a general form here for an arbitrary property \cond{P} as in \Cref{sec:uniform}.

\subsubsection{A witness over a large field}
Gerhardt's theorem states that, over a large enough $\F$, conjugates of noncentral elements of $\SL_N(\F)$ generate a Zariski dense subgroup of $\SL_N(\F)$ as soon as their eigenspaces are not too large.
We will only need the following special case for elements of support $s$.

\begin{theorem}[{\cite[Thm.~1.1]{Gerhardt}}]\label{thm:gerhardt}
Let $\F$ be an uncountable algebraically closed field of characteristic $p>0$, let $s\geq1$ and $N=3s$, and let $h\in\SL_N(\F)$ have support $s$. 
Then there are three conjugates of $h$ that generate a Zariski dense subgroup of $\SL_N(\F)$.
\end{theorem}

Let us now prove that these three conjugates form a full triple.

\begin{lemma}\label{lem:gerhardtwitness}
Let $\F$ be an uncountable algebraically closed field of characteristic $p>N$, and let $h\in\SL_N(\F)$ have support $s\geq1$.
Then some triple of $\SL_N(\F)$-conjugates of $h$ is full.
\end{lemma}

\begin{proof}
Gerhardt's theorem applies and gives conjugates $h_1,h_2,h_3$ of $h$ generating a Zariski dense subgroup of $\SL_N(\F)$.
Note that the stabilizer and the pointwise stabilizer of a subspace are Zariski closed, so a subspace which is invariant or fixed under $h_1,h_2,h_3$ is also invariant or fixed under $\SL_N(\F)$.

\emph{Condition \cond{F1}.}
The span $U$ of the images of the $h_i-1$ is a nonzero subspace of $\F^N$ invariant under the $h_i$, so $U=\F^N$ as $\SL_N(\F)$ acts irreducibly on $\F^N$, and their common kernel $W$ is fixed pointwise by the $h_i$, so $W=0$.
This is \cond{F1} by \Cref{lem:gramrank}, and by \Cref{lem:gramgroup} the $\hh_j$ are then the matrices of the $h_j$ in a basis of $\F^N$, so the group $H=\langle\hh_1,\hh_2,\hh_3\rangle$ of \Cref{sec:full} is conjugate in $\GL_N(\F)$ to $\langle h_1,h_2,h_3\rangle$, and hence also Zariski dense in $\SL_N(\F)$.

\emph{Condition \cond{F2}.}
As $p\nmid N$, the Lie algebra $\slie_N(\F)$ is a simple $\SL_N(\F)$-module (see for example \cite[Hauptsatz]{Hiss}), hence an absolutely irreducible $H$-module by density and the fact that $\F$ is algebraically closed.

\emph{Condition \cond{F3}.}
By density, $H$ is infinite.
\end{proof}

\begin{remark}\label{rem:twoconj}
The use of Gerhardt's theorem in the proof of \Cref{lem:gerhardtwitness} explains why we need three conjugates instead of two in our argument.
For $s\geq2$, the general form of Gerhardt's theorem \cite[Thm.~1.1]{Gerhardt} also gives two conjugates of an element of support $s$ in $\SL_{2s}(\F)$ generating a Zariski dense subgroup, but only if its minimal polynomial does not have degree $2$.
For an involution $h$ this is clear, as any two involutions generate a dihedral group.
The exception is also genuine when $\theta^2=0$.
In this case, we have $\pi\iota=0$, as $\theta^2=\iota(\pi\iota)\pi$.
Consider two conjugates $x_1hx_1^{-1}$ and $x_2hx_2^{-1}$ in block position with a block $U$ of dimension $2s$, as the analogue of \cond{F1} for pairs would require.
The diagonal blocks of their Gram matrix vanish, and the off-diagonal blocks $\Gamma_{12}=\pi x\iota$ and $\Gamma_{21}=\pi x^{-1}\iota$, with $x=x_1^{-1}x_2$, are invertible by \Cref{lem:gramrank}.
By \Cref{lem:gramgroup}, the two conjugates act on $U$ by $1+E_1\Gamma$ and $1+E_2\Gamma$, and conjugation by $\mathrm{diag}(1,\Gamma_{12})$ transforms them as follows,
\[
  1 + E_1 \Gamma = \begin{pmatrix}1&\Gamma_{12}\\0&1\end{pmatrix}\mapsto\begin{pmatrix}1&1\\0&1\end{pmatrix}
  \quad\text{and}\quad
  1 + E_2 \Gamma = \begin{pmatrix}1&0\\\Gamma_{21}&1\end{pmatrix}\mapsto\begin{pmatrix}1&0\\\Gamma_{12}\Gamma_{21}&1\end{pmatrix}.
\]
The matrices on the right and their inverses lie in $\Mat_2(R)$ for the commutative algebra $R=\F[\Gamma_{12}\Gamma_{21}]$, of dimension at most $s$ over $\F$.
So the group they generate lies in the unit group of $\Mat_2(R)$, a closed subgroup of $\GL_{2s}(\F)$ of dimension at most $4s<\dim\SL_{2s}(\F)$ for $s\geq2$, and it is not Zariski dense.
Concretely, for $\F=\F_p$ the order of the unit group is at most $|R|^4\leq p^{4s}<|\SL_{2s}(\F_p)|$.\footnote{Note that for $s=1$ and $\F=\F_p$ we get $R=\F_p$, and the two matrices are elementary matrices generating $\SL_2(\F_p)$. So pairs of transvections in block position generate the special linear group of the plane they move, see \Cref{rem:halasi}.}
\end{remark}

\subsubsection{Descent to a finite field}
A witness over a huge field is of no use by itself.
But a property which is uniformly certified in bounded degree is open, so a counting argument brings the witness down to a finite field, in the spirit of Bajpai, Dona and Helfgott \cite[Cor.~2.12, 2.13]{BDHdim}.

For the rest of \Cref{sec:witness}, we fix a finite field $\F_q$ of characteristic $p$ and a property \cond{P} which is uniformly certified in degree $D$ and does not depend on the field, and we assume that $q>3(N+1)(D+1)$.

\begin{lemma}\label{lem:descent}
Let $h\in\SL_N(\F_q)$ have support $s$.
If $h$ has a witness for \cond{P} over some field $\F\supseteq\F_q$, then it has one over $\F_q$.
\end{lemma}

\begin{proof}
Let $\boldsymbol z_0\in\SL_N(\F)^3$ be a witness for \cond{P} over $\F$.
As \cond{P} is uniformly certified in degree $D$, there is a certificate $F$ for \cond{P} at $\boldsymbol z_0$, over $\F$ and with $v=(\iota,\pi)$, of degree at most $D$ in each copy of $\mathcal{M}$.
To evaluate $F$ at arbitrary matrices we clear denominators in
\[
  g\cdot v=\left(g\iota,\ \frac{\pi\adj(g)}{\det g}\right),
\]
where the entries of $g\iota$ and $\pi\adj(g)$ have degree $1$ and $N-1$ in the entries of $g$.
Consider a monomial of $F$ of degree $d_a$ and $d_b$ in the two components of the $i$-th copy of $\mathcal{M}$, where $d_a+d_b\leq D$.
Evaluated at $\boldsymbol x\cdot v$ and multiplied by $\det(x_i)^{D+1}$, it becomes a polynomial in the entries of $x_i$ of degree $d_a+(N-1)d_b+N(D+1-d_b)\leq(N+1)(D+1)$, and it is divisible by $\det x_i$ as $d_b\leq D$.
Hence
\[
  Q(\boldsymbol x)=\prod_{i=1}^{3}\det(x_i)^{D+1}\cdot F(\boldsymbol x\cdot v)
\]
is a polynomial over $\F$ in the entries of $x_1,x_2,x_3$, of total degree at most $3(N+1)(D+1)$ and divisible by each $\det x_i$.
It is nonzero, since $Q(\boldsymbol z_0)\neq0$.
By the Schwartz--Zippel lemma \cite{Schwartz}, applied to the finite subset $\F_q$ of $\F$, the number of triples $\boldsymbol x\in\Mat_N(\F_q)^3$ at which $Q$ vanishes is at most
\[
  3(N+1)(D+1)\,q^{3N^2-1}
  <
  q^{3N^2} = |\Mat_N(\F_q)^3|.
\]
So there is $\boldsymbol x\in\Mat_N(\F_q)^3$ with $Q(\boldsymbol x)\neq0$, and then each $x_i$ is invertible and $F(\boldsymbol x\cdot v)\neq0$.

It remains to correct the determinants of the $x_i$.
Write $h=1+\theta$.
As $\dim\ker\theta=2s>s=\dim\im\theta$, for every $\lambda\in\F_q^\times$ there is $c\in\GL_N(\F_q)$ which is the identity on a hyperplane containing $\im\theta$ and multiplication by $\lambda$ on a complementary line in $\ker\theta$.
Then $\det c=\lambda$ and $c\cdot v=(c\iota,\pi c^{-1})=v$.\footnote{Indeed, $c$ fixes $\im\theta=\im\iota$ pointwise, so $c\iota=\iota$, and for every $w$ the vector $c^{-1}w-w$ lies in the chosen line in $\ker\theta=\ker\pi$, so $\pi c^{-1}w=\pi w$.}
Taking such $c_i$ with $\lambda=(\det x_i)^{-1}$ and putting $z_i=x_ic_i$ gives $\boldsymbol z\in\SL_N(\F_q)^3$ with $\boldsymbol z\cdot v=\boldsymbol x\cdot v$.
As $\SL_N(\F_q)\leq\SL_N(\F)$, the certificate $F$ shows that $\boldsymbol z$ is a witness for \cond{P} over $\F$, and hence over $\F_q$, as \cond{P} does not depend on the field.
\end{proof}

\subsubsection{A witness in \texorpdfstring{$G$}{G}}
The descent gives witnesses in dimension $N$, and we now move them into $G=\SL_n(\F_q)$.

\begin{lemma}\label{lem:witnessG}
Suppose that every element of $\SL_N(\F_q)$ of support $s$ has a witness for \cond{P} over $\F_q$.
Then for every $n\geq N$, every element of $\SL_n(\F_q)$ of support $s$ has a witness for \cond{P} over $\F_q$.
\end{lemma}

\begin{proof}
Write $h=1+\theta$ with $\theta=\iota\pi$ as in \Cref{sec:conjugates}.
As $\dim\ker\theta=n-s$ and $\dim\im\theta=s$, there is a subspace $W\leq\ker\theta$ of dimension $n-N$ with $W\cap\im\theta=0$, and a complement $U$ of $W$ in $\F_q^n$ containing $\im\theta$.
So $h=h_U\oplus1_W$, where $h_U\in\SL(U)\cong\SL_N(\F_q)$ has support $s$.
As $\iota$ has image in $U$ and $\pi$ vanishes on $W$, we have $h_U-1=\iota\,\pi|_U$, a factorization as in \Cref{sec:conjugates}.
By hypothesis, $h_U$ with this factorization has a witness $\boldsymbol z\in\SL(U)^3$ for \cond{P}.
Put $y_i=z_i\oplus1_W\in\SL_n(\F_q)$.
Then $\pi y_i^{-1}y_j\iota=\pi|_U z_i^{-1}z_j\iota$ for all $i,j$, so $\boldsymbol y$ and $\boldsymbol z$ have the same Gram matrix, and $\boldsymbol y$ is a witness for \cond{P}.
\end{proof}

\subsubsection{Escape}
We now have both ingredients of escape in the sense of \Cref{rem:certificate}, a witness in $G$ from the two lemmas above and a certificate at it from uniform certification.

\begin{corollary}\label{cor:shortconj}
Suppose that every element of $\SL_N(\F_q)$ of support $s$ has a witness for \cond{P} over some field containing $\F_q$.
Let $n\geq N$, let $A$ be a symmetric generating set of $\SL_n(\F_q)$, and let $h\in A$ have support $s$.
Then $h$ has a witness $\boldsymbol x$ for \cond{P} with $x_1,x_2,x_3\in A^{k}$ and $k<n^{2D}$.
\end{corollary}

\begin{proof}
By \Cref{lem:descent,lem:witnessG}, applied in turn, $h$ has a witness $\boldsymbol y\in\SL_n(\F_q)^3$ for \cond{P}.
As \cond{P} is uniformly certified in degree $D$, there is a certificate for \cond{P} at $\boldsymbol y$ over $\F_q$, of degree at most $D$ in each copy of $\mathcal{M}$.
\Cref{lem:escapeslots}, applied to the $\F_q[\SL_n(\F_q)]$-module $\mathcal{M}$ of dimension $2ns$, gives $x_1,x_2,x_3\in A^{k}$ with $k<(2ns+1)^{D}\leq n^{2D}$, as $n\geq3s$, at which the certificate does not vanish, so $\boldsymbol x=(x_1,x_2,x_3)$ is a witness for \cond{P}.
\end{proof}

\subsection{A short transvection and the large-prime case}\label{sec:shorttransvection}
We now put everything together in the case of large primes.

First of all, we shall use the fact that Babai's conjecture is known to hold in bounded rank, by Breuillard, Green and Tao \cite{BGT} and Pyber and Szab\'o \cite{PyberSzabo}.
Here, we use the more explicit later version of Bajpai, Dona and Helfgott for $\SL_d$.

\begin{theorem}[{\cite[Main Theorem]{BDHuntwisted}}]\label{thm:boundedrank}
Let $d\geq2$, and let $p>2d$ be a prime.
Then every symmetric generating set $S$ of $\SL_d(\F_p)$ satisfies
\[
  \diam(\SL_d(\F_p),S)\leq d^{O(d^4)}(\log p)^{O(d^2)}.
\]
\end{theorem}

Escape and the identification of the block group now give a short transvection.

\begin{proposition}\label{prop:transvection}
Let $n\geq N$, let $A$ be a symmetric generating set of $G=\SL_n(\F_p)$, and let $h\in A$ have support $s \geq 2$.
If $p>3(N+1)(D(s)+1)$ with $D(s)$ as in \eqref{eq:Ds}, then $A^{m}$ contains a transvection for some
\[
  m\leq n^{2D(s)+O(s^4)}(\log p)^{O(s^2)}
  = n^{\exp(O(s\log s))} (\log p)^{O(s^2)}.
\]
\end{proposition}

\begin{proof}
Let $D=D(s)$.
By \Cref{prop:certificate}, fullness is uniformly certified in degree $D$, and it does not depend on the field.
By \Cref{lem:gerhardtwitness}, which applies as $p>N$, every element of $\SL_N(\F_p)$ of support $s$ has a witness for fullness over an uncountable algebraically closed field.
So \Cref{cor:shortconj}, with $q=p>3(N+1)(D+1)$, gives a witness $\boldsymbol x$ for fullness with $x_1,x_2,x_3\in A^{k}$ and $k<n^{2D}$.
Thus the triple $(h_1,h_2,h_3)$ with $h_i=x_ihx_i^{-1}$ is full, and $h_i^{\pm1}\in A^{2k+1}$.
Let $U$ and $W$ be its block and co-block, and let $K=\{g\oplus1_W\mid g\in\SL(U)\}\cong\SL_N(\F_p)$.
As $p>3(N+1)(D+1)\geq N+3$, \Cref{prop:identification} gives $H=\SL_N(\F_p)$, so by \cond{F1} and \Cref{lem:gramgroup} the $h_i$ generate $K$.

Let $S=\{1,h_1^{\pm1},h_2^{\pm1},h_3^{\pm1}\}$.
As $p>2N$, \Cref{thm:boundedrank} with $d=N$ gives
\[
  \diam(K,S)\leq N^{O(N^4)}(\log p)^{O(N^2)}\leq n^{O(s^4)}(\log p)^{O(s^2)}.
\]
For a transvection $t$ of $\SL(U)$, the transvection $t\oplus1_W$ of $G$ is thus a word of length at most $\diam(K,S)$ in $S\subseteq A^{2k+1}$, so it lies in $A^{m}$ for some $m\leq n^{2D+O(s^4)}(\log p)^{O(s^2)}$.
\end{proof}

\begin{remark}\label{rem:transvectionF1F2}
Suppose that the order of $h$ is divisible by $p$ or larger than $J_N$, that $n\geq N$ and that $p>3(N+1)(D_0(s)+1)$ with $D_0(s)$ as in \eqref{eq:D0}.
The proof of \Cref{prop:transvection} then works with the conjunction of \cond{F1} and \cond{F2} in place of fullness and $D_0(s)$ in place of $D(s)$, using \Cref{rem:D0} in place of \Cref{prop:certificate} and \Cref{rem:F3} in place of \Cref{prop:identification}.
It shows that $A^{m}$ contains a transvection for some
\[
  m\leq n^{2D_0(s)+O(s^4)}(\log p)^{O(s^2)}=n^{O(s^8)}(\log p)^{O(s^2)},
\]
where the exponent on $n$ is polynomial in $s$.
\end{remark}

\begin{remark}\label{rem:halasi}
For $s=1$ the element $h$ is already a transvection, so \Cref{prop:transvection} is trivial.
Its proof, however, gives more than a transvection, namely the whole group $\{g\oplus1_W\mid g\in\SL(U)\}$, and in particular the whole transvection group $\{1+\lambda(t-1)\mid\lambda\in\F_p\}$ of each transvection $t$ in it.
For $s=1$ this is still informative, and the argument then shrinks to a few lines and recovers the reduction step in Halasi's proof of \Cref{thm:halasi} \cite[Thm.~3.2]{Halasi}.
Here is how this works.

Let $p$ be a prime, and let $h\in A$ be a transvection, so that $h-1=\iota\pi$ with $\pi\iota=0$.
Here two conjugates suffice (see the footnote to \Cref{rem:twoconj}).
By \Cref{lem:gramrank}, the pair $(h,xhx^{-1})$ is in block position with a block of dimension $2$ if and only if its Gram matrix \eqref{eq:gram2} is invertible.
As $\pi\iota=0$, its determinant is $-(\pi x\iota)(\pi x^{-1}\iota)$, so this happens if and only if $F(x\cdot v)\neq0$ for the polynomial $F(a,b)=(\pi a)(b\iota)$ of degree $2$ on $\mathcal{M}$.
A witness is the transvection $y=1+e\psi$ for any $e\in V$ and $\psi\in V^*$ with $\pi e=1$, $\psi\iota=1$ and $\psi e=0$, since then $\pi y\iota=1$ and $\pi y^{-1}\iota=-1$.
So \Cref{lem:escapepoly} gives such an $x\in A^{k}$ with $k<(2n+1)^2$.
By \Cref{lem:gramgroup}, the elements $h$ and $xhx^{-1}$ then act on their block $U$ of dimension $2$ as the elementary matrices
\[
  \begin{pmatrix}1&\pi x\iota\\0&1\end{pmatrix}
  \quad\text{and}\quad
  \begin{pmatrix}1&0\\\pi x^{-1}\iota&1\end{pmatrix},
\]
which generate $\SL_2(\F_p)$, and they fix $W$ pointwise.
So the identification of the block group is automatic, and Helfgott's theorem \cite{Helfgott} writes every element of $\SL(U)$, and in particular a whole transvection group of $G$, as a word of length $(\log p)^{O(1)}$ in $h^{\pm1}$ and $xh^{\pm1}x^{-1}$, which lie in $A^{2k+1}$.
Hence $A^{m}$ contains a whole transvection group for some $m=O(n^2(\log p)^{O(1)})$, which is \cite[Thm.~3.2]{Halasi} with the same bound.\footnote{The main part of Halasi's proof shows that a generating set containing a whole transvection group has diameter $n^{O(1)}$ \cite[Thm.~1.5]{Halasi}. We do not reprove it, but only use it through \Cref{thm:halasi}.}
\end{remark}

We can now deduce the large-field case of our main theorem for prime fields.

\begin{proof}[Proof of \Cref{thm:largep} for prime fields]
As explained in \Cref{sec:guide}, we may assume that $s\geq2$ and that $A$ contains an element of support $s$.
Put $q_0(s)=3(N+1)(D(s)+1)$ with $D(s)$ as in \eqref{eq:Ds}.
We will choose $C(s)\geq q_0(s)$, so that $p>C(s)$ gives $p>q_0(s)$.
If $n<N$, then \Cref{thm:boundedrank} with $d=n$ and $S=A$ gives
\[
  \diam(G,A)\leq n^{O(n^4)}(\log p)^{O(n^2)}\leq n^{O(s^4)}(\log p)^{O(s^2)}.
\]
Otherwise, by \Cref{prop:transvection} the set $X=A^{m}$ contains a transvection for some $m\leq n^{2D(s)+O(s^4)}(\log p)^{O(s^2)}$.
It is symmetric and generates $G$, so \Cref{thm:halasi} gives $\diam(G,X)\leq(n\log p)^{O(1)}$.
It follows from \eqref{eq:reduction} that
\[
  \diam(G,A)
  \leq m\cdot\diam(G,X)
  \leq n^{2D(s)+O(s^4)}(\log p)^{O(s^2)},
\]
and this bound also holds when $n<N$.
Here $2D(s)+O(s^4)$ and $q_0(s)$ are both $\exp(O(s\log s))$, so we may indeed take $C(s)=\exp(O(s\log s))$ at least $q_0(s)$.
\end{proof}

\subsection{Elements of order divisible by \texorpdfstring{$p$}{p}}\label{sec:unipotent}
When the order of $h$ is divisible by $p$, the condition \cond{F3} is not needed by \Cref{rem:F3}, and the certificate degree drops to $D_0(s)=O(s^8)$ of \eqref{eq:D0}.
Since the crossover with \Cref{thm:fixedp} is the threshold $3(N+1)(D+1)$ of the descent, this makes the whole exponent polynomial in $s$.

\begin{proof}[Proof of \Cref{thm:unipotent}]
As explained in \Cref{sec:guide}, we may assume that $A$ contains an element of support $s$ whose order is divisible by $p$.
Put $D_0=D_0(s)$.
If $p\leq3(N+1)(D_0+1)$, then the proof of \Cref{thm:fixedp} gives
\[
  \diam(G,A)\leq n^{9ps^2+O(1+\log\log p)}\leq n^{O(s^{11})},
\]
as $D_0=O(s^8)$.
Otherwise we argue as in the proof of \Cref{thm:largep} for prime fields, with \Cref{rem:transvectionF1F2} in place of \Cref{prop:transvection}, and obtain
\[
  \diam(G,A)\leq n^{2D_0+O(s^4)}(\log p)^{O(s^2)}=n^{O(s^8)}(\log p)^{O(s^2)}.
\]
In both cases the diameter is at most $n^{O(s^{11})}(\log p)^{O(s^2)}$.
\end{proof}

\section{Large fields in general}\label{sec:fq}
In the previous section we proved \Cref{thm:largep} for prime fields.
In this section we prove it for arbitrary finite fields, with explicit but much larger constants.
Let $q=p^e$ be any prime power, let $V=\F_q^n$ and $G=\SL(V)=\SL_n(\F_q)$, and let $A$ be a symmetric generating set of $G$ containing an element $h$ of support $s$.
We put $N=3s$ as before.

A large part of \Cref{sec:large} does not care about the field.
Escape works over $\F_q$, the Gram matrix and block position are defined over any field, the certificate for \cond{F1}, Gerhardt's theorem and the Schwartz--Zippel descent work in every characteristic, and \Cref{thm:halasi} holds for all $q$.
The argument breaks down in one place, after a full triple has already been found, namely at the block group.
Conditions \cond{F1}--\cond{F3} were designed to guarantee $H=\SL_N(\F_p)$ (see \Cref{prop:identification}), but over $\F_q$ they no longer imply $H=\SL_N(\F_q)$.
Here is an example.
If $h$ and $x_1,x_2,x_3$ have entries in $\F_p$, then so do the Gram matrix and the $\hh_j$, so $H\leq\SL_N(\F_p)$, and \Cref{sec:large} provides such triples with $H=\SL_N(\F_p)$ for large $p$.
They satisfy \cond{F1}--\cond{F3} also when regarded over $\F_q$, since \cond{F1} and \cond{F3} do not depend on the field and \cond{F2} asks for absolute irreducibility, yet $H\neq\SL_N(\F_q)$ when $q>p$.
In the same way, triples defined over a subfield $\F_{q'}$ may generate $\SL_N(\F_{q'})$, and if $h$ and the $x_i$ preserve a hermitian form over a subfield $\F_{q'^2}$, then $H$ is trapped inside the special unitary group of its restriction to the block, a copy of $\SU_N(q')\leq\SL_N(\F_{q'^2})$.\footnote{Indeed, then $\ker\theta_i=(\im\theta_i)^\perp$ for each $i$, so the co-block is $W=U^\perp$, block position says that the form is nondegenerate on $U$, and $H$ preserves its restriction to $U$.}
Nor can such triples be excluded by a certificate of bounded degree.\footnote{For $h$ over $\F_{q'}$, a certificate $F$ for $H=\SL_N(\F_q)$ of degree $D$ vanishes at all triples over $\F_{q'}$, so $\det(x_1x_2x_3)^{D+1}F(\boldsymbol x\cdot v)$, as in the proof of \Cref{lem:descent}, vanishes on $\Mat_n(\F_{q'})^3$. For $q'>3(n+1)(D+1)$ it is then the zero polynomial, and so it vanishes also at the witness.}

We deal with this problem by accepting it.
In order to handle the possible new block groups, we replace the theorems of Jordan, Nori and Guralnick by a theorem of Larsen and Pink \cite{LarsenPink}, in the explicit version of Bajpai and Dona \cite{BajpaiDona}.
After replacing \cond{F2} by a condition adapted to it and \cond{F3} by a stronger largeness condition, we will show that the block group $H$ contains $\SL_N(\F_{q'})$ or $\SU_N(q')$ for some $q'$ as a subgroup of bounded index.
Since unitary groups may now appear, and the field need not be prime and may have small characteristic, \Cref{thm:boundedrank} no longer applies at the final step, and we use instead the explicit bounded-rank result of Bajpai, Dona and Helfgott \cite{BDHdim} for special linear groups in every characteristic.

\subsection{Finite subgroups of \texorpdfstring{$\PGL_N$}{PGL\_N}}
All fields in this section have characteristic $p$, and we work with varieties in the classical sense, as Zariski closed sets of points over algebraically closed fields.
Let $\PGL_N$ denote the algebraic group, realized as the image of the adjoint representation $\Ad\colon\SL_N\to\GL(\slie_N)$.
We write endomorphisms of $\slie_N$ as matrices in the standard basis of $\slie_N$ as in \Cref{sec:certificate}, so that $\End(\slie_N)$ is the affine space of $(N^2-1)\times(N^2-1)$ matrices, and $\PGL_N$ is a closed subvariety of it defined over $\F_p$, with $\PGL_N(\F)=\Ad(\SL_N(\F))$ for every algebraically closed field $\F$.
An algebraic subgroup of $\PGL_N(\Fb)$ is a Zariski closed subgroup, not necessarily defined over $\F_p$, and its degree is its degree as a subvariety of $\End(\slie_N(\Fb))$ \cite[Def.~1]{Heintz}, \cite[\S2.2]{BajpaiDona}.
Our main input is a theorem of Larsen and Pink \cite[Thm.~0.5]{LarsenPink}, in the explicit form of Bajpai and Dona.
We only need it for the group $\PGL_N$, and state it in that case.\footnote{Their theorem works for all connected almost simple adjoint groups $\mathbf{G}\leq\GL_m$. The bounds are in terms of $m$, $d=\dim\mathbf{G}$, the rank $r$, the degree $\Delta$ of $\mathbf{G}$ and the degree of inversion. Our $\PGL_N\leq\GL(\slie_N)$ is their adjoint group of type $A_{N-1}$, with $m=d=N^2-1$, $r=N-1$, $\Delta=\exp(O(N^2\log N))$ and inversion degree $\leq d$ \cite[Prop.~4.2, (7.2)]{BajpaiDona}. Their degrees use $\det^{-1}$ as an extra coordinate \cite[\S3.1]{BajpaiDona}, which is $1$ on $\PGL_N$ and so changes nothing \cite[Lem.~2]{Heintz}.}

\begin{theorem}[{\cite[Thm.~6.7]{BajpaiDona}}]\label{thm:bajpaidona}
For every $N\geq2$ there are constants $B(N)=\exp(O(N^6\log N))$ and $K(N)=\exp(\exp(O(N^{10}\log N)))$ such that the following holds.
Let $H$ be a finite subgroup of $\SL_N(\Fb)$ such that $\lvert\Ad(H)\rvert>K(N)$ and $\Ad(H)$ is not contained in any proper algebraic subgroup of $\PGL_N(\Fb)$ of degree at most $B(N)$.
Then there is a Steinberg endomorphism $\sigma$ of $\PGL_N(\Fb)$ such that the derived subgroup of $\PGL_N(\Fb)^{\sigma}$ is simple and lies in $\Ad(H)$, and $\Ad(H)\leq\PGL_N(\Fb)^{\sigma}$.
\end{theorem}

Here a Steinberg endomorphism is an endomorphism $\sigma$ of the algebraic group $\PGL_N(\Fb)$, that is, a homomorphism given by polynomials in the matrix entries, such that $\sigma^m=\Fr^a$ for some $m,a\geq1$, where the Frobenius map $\Fr$ raises the entries of a matrix to the power $p$, and $\PGL_N(\Fb)^\sigma$ is its group of fixed points.
The endomorphism $\sigma$ in \Cref{thm:bajpaidona} is algebraic by its construction in the proof of \cite[Prop.~6.5]{BajpaiDona}.\footnote{Bajpai and Dona phrase Steinberg endomorphisms as abstract automorphisms \cite[\S4.4]{BajpaiDona}, but the one they construct is an isogeny, as in \cite[Lem.~9.4]{LarsenPink}.}
Up to conjugation, the fixed points of such an endomorphism are the familiar finite groups of type $A$.
We describe them by extending conjugation $\Ad$ on $\slie_N$ to $\GL_N$.

\begin{lemma}\label{lem:fixedpoints}
Let $N\geq4$, and let $\sigma$ be a Steinberg endomorphism of $\PGL_N(\Fb)$.
Then there are $g\in\SL_N(\Fb)$ and a power $q'$ of $p$ such that
\[
  \PGL_N(\Fb)^\sigma=\Ad(g^{-1}Mg)
  \qquad\text{with}\qquad
  M=\GL_N(\F_{q'})\ \text{or}\ M=\GU_N(q').
\]
Let $L$ be $\SL_N(\F_{q'})$ or $\SU_N(q')$, respectively.
Then $L$ is perfect, and $\Ad(L)$ is the derived subgroup of $\Ad(M)$ of index at most $N$.
\end{lemma}

\begin{proof}
By the classification of Steinberg endomorphisms, we have $\sigma=\mathrm{int}_y\circ\sigma_0$, where $\mathrm{int}_y$ is conjugation by some $y\in\PGL_N(\Fb)$, and $\sigma_0$ is either $\Fr^e$ for some $e\geq1$ or its composite with the map induced by the inverse transpose on $\SL_N$ \cite[Thm.~22.5, Prop.~22.7 and Exs.~21.2 and~22.6]{MalleTesterman}.
The fixed points of $\sigma_0$ are $\Ad(M)$ with $M=\GL_N(\F_{q'})$ or $M=\GU_N(q')$, respectively, where $q'=p^e$ \cite[Table~22.1]{MalleTesterman}.
By the Lang--Steinberg theorem \cite[Thm.~21.7]{MalleTesterman} we can write $y=z\sigma_0(z)^{-1}$ with $z\in\PGL_N(\Fb)$, and then $\mathrm{int}_{z}^{-1}\circ\sigma\circ\mathrm{int}_{z}=\sigma_0$.
So $\PGL_N(\Fb)^\sigma=z\Ad(M)z^{-1}$, and writing $z=\Ad(g^{-1})$ with $g\in\SL_N(\Fb)$ gives $z\Ad(M)z^{-1}=\Ad(g^{-1}Mg)$.

As $N\geq4$, the group $L$ is perfect, and $M/L$ is abelian, so $[M,M]=L$ and the derived subgroup of $\Ad(M)$ is $\Ad(L)$.
The kernel of $\Ad$ on $M$ is the group $Z$ of scalar matrices in $M$, so $\lvert\Ad(M):\Ad(L)\rvert=|M:LZ|$.
The determinant maps $M$ onto a cyclic group $C$ of order $q'-1$ or $q'+1$, respectively, with kernel $L$, and the scalars in $M$ are the $c\cdot1$ with $c\in C$.\footnote{Here $\GU_N(q')$ consists of the $x\in\GL_N(\F_{q'^2})$ with $\Fr^e(x)x^{\top}=1$, where $q'=p^e$. So its determinants and scalars are the $c$ with $\Fr^e(c)c=1$, which form a cyclic group of order $q'+1$, and each such $c$ is the determinant of $\mathrm{diag}(c,1,\dots,1)$.}
So the determinant maps $Z$ onto the subgroup of $N$-th powers in $C$, which has index at most $N$ in the cyclic group $C$, and hence $|M:LZ|\leq N$.
\end{proof}

Joining the two preceding results, it follows that if $H$ satisfies the two hypotheses of \Cref{thm:bajpaidona}, then after conjugating $H$ by some $g\in\SL_N(\Fb)$ we have $\Ad(L)\leq\Ad(H)\leq\Ad(M)$.
So up to conjugation and scalars, $H$ lies between $\SL_N(\F_{q'})$ and $\GL_N(\F_{q'})$, or between $\SU_N(q')$ and $\GU_N(q')$.
Removing the scalars costs only a bounded index.

\begin{corollary}\label{cor:sandwich}
Let $N\geq4$, and let $H$ be a finite subgroup of $\SL_N(\Fb)$ satisfying the hypotheses of \Cref{thm:bajpaidona}.
Then there are $g\in\SL_N(\Fb)$ and a power $q'$ of $p$ such that $gHg^{-1}$ contains $\SL_N(\F_{q'})$ or $\SU_N(q')$ as a subgroup of index at most $N^2$.
\end{corollary}

\begin{proof}
Let $g$, $M$ and $L$ be as in \Cref{lem:fixedpoints} for the Steinberg endomorphism given by \Cref{thm:bajpaidona}, and replace $H$ by $gHg^{-1}$.
Then $\Ad(L)\leq\Ad(H)\leq\Ad(M)$, and hence $\lvert\Ad(H):\Ad(L)\rvert\leq N$.
The kernel of $\Ad$ on $\SL_N$ is the group $\mu_N$ of scalars of order dividing $N$, so this says that $L\mu_N\leq H\mu_N$ with $|H\mu_N:L\mu_N|\leq N$.
As $L$ is perfect and $\mu_N$ is central, we get $L=[L\mu_N,L\mu_N]\leq[H\mu_N,H\mu_N]=[H,H]\leq H$, and $|H:L|\leq|H\mu_N:L\mu_N|\cdot|\mu_N|\leq N^2$.
\end{proof}

\subsection{Strongly full triples}
We now adapt the full triples of \Cref{sec:full} to arbitrary finite fields.
Condition \cond{F1} ensuring block position with a block of dimension $N$ stays as it is.
Conditions \cond{F2} and \cond{F3} were there to identify the block group $H$.
Now \Cref{thm:bajpaidona} does this job, so we would like $H$ to satisfy its two hypotheses.
For \cond{F3} this is a small change.
The first hypothesis asks that $\lvert\Ad(H)\rvert>K(N)$, and as the kernel of $\Ad$ on $\SL_N$ has order at most $N$, it suffices that $|H|>N\cdot K(N)$.
So the bound $J_N$ of \cond{F3} becomes $N\cdot K(N)$, and its certificate is built in the same way.
For \cond{F2} the change looks larger.
The second hypothesis of \Cref{thm:bajpaidona} asks that $\Ad(H)$ is not contained in any proper algebraic subgroup $\mathbf{H}$ of $\PGL_N(\Fb)$ of degree at most $B=B(N)$.
This hypothesis is not visibly open of bounded degree in the Gram matrix, so we replace it by a stronger condition modelled on \cond{F2}.

Recall from \Cref{sec:certificateF2} that \cond{F2} holds if and only if $\Ad(H)$ spans $\End(\slie_N)$, that is, if and only if no nontrivial linear equation holds on $\Ad(H)$.
For $p\nmid N$, as in \Cref{sec:large}, no nontrivial linear equation holds on the whole group $\PGL_N=\Ad(\SL_N)$ either, because $\slie_N$ is then an absolutely irreducible $\SL_N$-module \cite[Hauptsatz]{Hiss} and Burnside's theorem applies.
So \cond{F2} says that $\Ad(H)$ and $\PGL_N$ satisfy the same linear equations inside $\End(\slie_N)$.
Our replacement for \cond{F2} asks the same for polynomial equations of degree at most $B$, that is, $\Ad(H)$ and $\PGL_N$ should satisfy the same such equations.

To make this precise, let $\mathcal{P}_B$ be the space of polynomials of degree at most $B$ with coefficients in $\F_p$ in the entries of a matrix $X\in\End(\slie_N)$.
Let $\F$ be a field of characteristic $p$.
For a subset $Z\subseteq\End(\slie_N(\overline{\F}))$ we write $I(Z)$ for the ideal of polynomials over $\overline{\F}$ which vanish on $Z$, and
\[
  I(Z)_{\leq B}=I(Z)\cap(\mathcal{P}_B\otimes\overline{\F})
\]
for its part of degree at most $B$.
For a field $\F$ of characteristic $p$, an element $h\in\SL_n(\F)$ of support $s$ and $x_1,x_2,x_3\in\GL_n(\F)$ we keep the Gram matrix $\Gamma$, the matrices $\hh_j=1+E_j\Gamma$ and the group $H=\langle\hh_1,\hh_2,\hh_3\rangle\leq\SL_N(\F)$ of \Cref{sec:full}.
We call the triple of conjugates $h_i=x_ihx_i^{-1}$ \emph{strongly full} if
\begin{itemize}
  \item[\cond{F1}] $\Gamma$ is invertible,
  \item[\cond{F2$'$}] $I(\Ad(H))_{\leq B}\subseteq I(\PGL_N(\overline{\F}))$, and
  \item[\cond{F3$'$}] $|H|>N\cdot K(N)$.
\end{itemize}
Thus \cond{F2$'$} is \cond{F2} with linear forms replaced by polynomials of degree at most $B$.
We now check that strong fullness gives the hypotheses of \Cref{thm:bajpaidona}.

\begin{lemma}\label{lem:fullq}
Let $H\leq\SL_N(\F_q)$ satisfy \cond{F2$'$} and \cond{F3$'$}.
Then $H$ satisfies the hypotheses of \Cref{thm:bajpaidona}.
\end{lemma}

\begin{proof}
We have $\lvert\Ad(H)\rvert\geq|H|/N>K(N)$ by \cond{F3$'$} since the kernel of $\Ad$ on $\SL_N$ has order at most $N$.
Suppose now that $\Ad(H)$ is contained in a proper algebraic subgroup $\mathbf{H}$ of $\PGL_N(\Fb)$ of degree at most $B$.
Let $\mathbf{H}_1,\dots,\mathbf{H}_k$ be its irreducible components, so that $\sum_i\deg\mathbf{H}_i=\deg\mathbf{H}\leq B$.
By \cite[Prop.~3]{Heintz}, each $\mathbf{H}_i$ is the set of common zeros of polynomials of degree at most $\deg\mathbf{H}_i$.
So $\mathbf{H}$ is the set of common zeros of the products $f_1\cdots f_k$ of one such polynomial $f_i$ for each $i$, and these products have degree at most $B$.
As $\mathbf{H}\neq\PGL_N(\Fb)$, one of these products does not vanish on $\PGL_N(\Fb)$.
It vanishes on $\Ad(H)\subseteq\mathbf{H}$, so it lies in $I(\Ad(H))_{\leq B}$ but not in $I(\PGL_N(\Fb))$, which contradicts \cond{F2$'$} for $\F=\F_q$, as $\overline{\F}_q=\Fb$.
\end{proof}

So by \Cref{cor:sandwich}, the block group of a strongly full triple contains $\SL_N(\F_{q'})$ or $\SU_N(q')$ as a subgroup of index at most $N^2$, up to conjugation.

\subsection{Escape: the certificate}
\subsubsection{Condition \texorpdfstring{\cond{F2$'$}}{(F2')} on short words}
We now show that \cond{F2$'$}, unlike the hypothesis of \Cref{thm:bajpaidona} it replaces, is an open condition, and so it can be certified as in \Cref{sec:certificate}.

Let $\F$ be a field of characteristic $p$ and $H\leq\SL_N(\F)$.
Since $I(\PGL_N(\overline{\F}))_{\leq B}\subseteq I(\Ad(H))_{\leq B}$ always holds, \cond{F2$'$} says that these two spaces have the same dimension.
The dimension of $I(\PGL_N(\overline{\F}))_{\leq B}$ can be expressed in terms of the affine Hilbert function of $\PGL_N \subseteq\End(\slie_N)$.
Let $\HF(B)$ be the codimension of $I(\PGL_N(\overline{\F}))_{\leq B}$ in $\mathcal{P}_B\otimes\overline{\F}$.
By the lemma below, the value $\HF(B)$ does not depend on the field $\F$.

\begin{lemma}\label{lem:fieldindep}
Let $\F$ be a field of characteristic $p$, and consider $\Fb \subseteq \overline{\F}$.
Then
\[
  I(\PGL_N(\overline{\F}))_{\leq B}=I(\PGL_N(\Fb))_{\leq B}\otimes_{\Fb}\overline{\F},
\]
where the ideal on the right is taken over $\Fb$.
In particular, $\HF(B)$ is the same over any field $\F$ of characteristic $p$.
\end{lemma}

\begin{proof}
Let $(b_k)$ be a basis of $\overline{\F}$ over $\Fb$, and write $P\in\mathcal{P}_B\otimes\overline{\F}$ as $P=\sum_kb_kf_k$ with $f_k\in\mathcal{P}_B\otimes\Fb$.
If $P$ vanishes on $\PGL_N(\overline{\F})$, then it vanishes on $\PGL_N(\Fb)$, and as the $f_k$ take values in $\Fb$ there, each $f_k$ vanishes on $\PGL_N(\Fb)$.

Conversely, let $f\in\mathcal{P}_B\otimes\Fb$ vanish on $\PGL_N(\Fb)$.
Then $f\circ\Ad$ is a polynomial in the entries of $g\in\SL_N$, using $g^{-1}=\adj(g)$, and it vanishes on $\SL_N(\Fb)$.
By the Nullstellensatz over $\Fb$, some power of it lies in the ideal generated by $\det g-1$, so it vanishes on $\SL_N(\overline{\F})$, that is, $f$ vanishes on $\Ad(\SL_N(\overline{\F}))=\PGL_N(\overline{\F})$.
\end{proof}

The space $I(\Ad(H))_{\leq B}$ thus has codimension at most $\HF(B)$, with equality if and only if \cond{F2$'$} holds.

\begin{lemma}\label{lem:F2rank}
Let $\F$ be a field of characteristic $p$, and let $H\leq\SL_N(\F)$ be generated by a symmetric set $S$.
Then a polynomial of degree at most $B$ vanishes on $\Ad(H)$ if and only if it vanishes on $\Ad(S^{\dim\mathcal{P}_B-1})$.
\end{lemma}

\begin{proof}
Let $H$ act on the space $\mathcal{P}_B\otimes\overline{\F}$ by $(g\cdot f)(X)=f(X\Ad(g))$, which preserves the degree.
Let $\lambda$ be the linear functional $f\mapsto f(1)$ on this space, where $1$ is the identity of $\End(\slie_N)$.
Then $\lambda(g\cdot f)=f(\Ad(g))$ for all $g\in H$.
So if $f$ does not vanish at $\Ad(y)$ for some $y\in H$, then $\lambda(y\cdot f)\neq0$, and by \Cref{lem:escape} there is $x\in S^m$ with $m<\dim\mathcal{P}_B$ and $f(\Ad(x))=\lambda(x\cdot f)\neq0$.
\end{proof}

The polynomials of degree at most $B$ vanishing on $\Ad(S^{\dim\mathcal{P}_B-1})$ are the solutions of a linear system with the matrix $\left(\mu(\Ad(w))\right)_{w,\mu}$, where $w\in S^{\dim\mathcal{P}_B-1}$ and $\mu$ runs over the monomials of degree at most $B$.
By the preceding lemma, the space of solutions is $I(\Ad(H))_{\leq B}$, so the rank of this matrix is the codimension of $I(\Ad(H))_{\leq B}$.
So \cond{F2$'$} holds if and only if
\begin{equation}\label{eq:F2rank}
  \rank\left(\mu(\Ad(w))\right)_{w,\mu}=\HF(B),
\end{equation}
that is, if and only if some minor of this matrix of size $\HF(B)$ does not vanish.

\subsubsection{The certificate}
The certificate is built as in \Cref{sec:certificate}.
As we now show, it has degree
\begin{equation}\label{eq:Dsq}
  D(s)=2s+2B(\dim\mathcal{P}_B)^2+(N\cdot K(N))^3=\exp(\exp(O(s^{10}\log s)))
\end{equation}
for all $s\geq2$, and in this section $D(s)$ denotes this degree in place of \eqref{eq:Ds}.
Here the first two terms are $\exp(O(s^{10}\log s))$ and the last one is $\exp(\exp(O(s^{10}\log s)))$.

\begin{proposition}\label{prop:certificateq}
Strong fullness is uniformly certified in degree $D(s)$ of \eqref{eq:Dsq}.
\end{proposition}

\begin{proof}
Let $\F$ be a field of characteristic $p$, let $n\geq N$, let $h\in\SL_n(\F)$ have support $s$, and let $\boldsymbol y\in\SL_n(\F)^3$ be a witness for strong fullness over $\F$.
We build a certificate $F=f_1f_2f_3$ for strong fullness at $\boldsymbol y$ as in \Cref{sec:certificate}, with one factor for each condition.
Two of them carry over directly.
Condition \cond{F1} is certified by the same $f_1$, of degree at most $2s$ in each copy of $\mathcal{M}$, and \cond{F3$'$} by $f_3$ built with $N\cdot K(N)$ in place of $J_N$, of degree at most $(N\cdot K(N))^3$.

For \cond{F2$'$}, let $H$ be the group of the triple $(y_ihy_i^{-1})$, generated by the set $S$ consisting of $1$ and the $\hh_j(\boldsymbol y\cdot v)^{\pm1}$.
By \eqref{eq:F2rank} there are words $w_1,\dots,w_{\HF(B)}$ of length at most $\dim\mathcal{P}_B-1$ in three noncommuting variables and their inverses, and monomials $\mu_1,\dots,\mu_{\HF(B)}\in\mathcal{P}_B$, with the following property.
For $Y\in\mathcal{M}^3$ put
\[
  A_r(Y)=\Ad\left(w_r(\hh_1(Y),\hh_2(Y),\hh_3(Y))\right),
\]
with $\Ad$ written in the basis of $\slie_N$ of \Cref{sec:certificate}.
Then the polynomial
\[
  f_2(Y)=\det\left(\mu_k(A_r(Y))\right)_{k,r}
\]
does not vanish at $Y=\boldsymbol y\cdot v$.
Conversely, if $f_2(\boldsymbol x\cdot v)\neq0$, then the matrix in \eqref{eq:F2rank} for the group of the triple $(x_ihx_i^{-1})$ has rank $\HF(B)$, so \cond{F2$'$} holds.

It remains to bound the degree of $f_2$.
The entries of $\hh_j(Y)^{\pm1}$ have degree at most $1$ in each copy of $\mathcal{M}$, so those of $w_r(\hh_1(Y),\hh_2(Y),\hh_3(Y))^{\pm1}$ have degree less than $\dim\mathcal{P}_B$.
Each entry of $A_r(Y)$ is a linear combination of products of an entry of this matrix and an entry of its inverse, so it has degree less than $2\dim\mathcal{P}_B$.
So each entry $\mu_k(A_r(Y))$ of the matrix in $f_2$ has degree less than $2B\dim\mathcal{P}_B$, as $\mu_k$ has degree at most $B$, and its determinant $f_2$, of size $\HF(B)\leq\dim\mathcal{P}_B$, has degree less than $2B(\dim\mathcal{P}_B)^2$ in each copy of $\mathcal{M}$.
Adding up the three degrees, $F=f_1f_2f_3$ is a certificate for strong fullness at $\boldsymbol y$ of degree at most $D(s)$ in each copy of $\mathcal{M}$.
\end{proof}

\subsection{Escape: the witness}
The witness is found as in \Cref{sec:witness}, with Gerhardt's theorem over a large field.

\begin{lemma}\label{lem:gerhardtwitnessq}
Let $\F$ be an uncountable algebraically closed field of characteristic $p$, and let $h\in\SL_N(\F)$ have support $s$.
Then some triple of $\SL_N(\F)$-conjugates of $h$ is strongly full.
\end{lemma}

\begin{proof}
Gerhardt's theorem holds in every characteristic, so the proof of \Cref{lem:gerhardtwitness} gives conjugates satisfying \cond{F1}, with $H$ Zariski dense in $\SL_N(\F)$.
So $H$ is infinite, which gives \cond{F3$'$}, and as $\Ad$ is Zariski continuous, the image $\Ad(H)$ is Zariski dense in $\Ad(\SL_N(\F))=\PGL_N(\F)$.
Hence every polynomial vanishing on $\Ad(H)$ vanishes on $\PGL_N(\F)$, which is \cond{F2$'$}.
\end{proof}

To bring this witness down to $\F_q$ and into $A$, we use \Cref{cor:shortconj}, which needs that strong fullness does not depend on the field.
This holds, as neither side of \eqref{eq:F2rank} changes if we regard $H$ as a group over a larger field, since the matrix is the same, and $\HF(B)$ is the same by \Cref{lem:fieldindep}.
Putting \Cref{prop:certificateq} and \Cref{lem:gerhardtwitnessq} together, we obtain the following.

\begin{proposition}\label{prop:witnessq}
Let $s\geq2$ and $n\geq N$, let $A$ be a symmetric generating set of $G=\SL_n(\F_q)$, and let $h\in A$ have support $s$.
If $q>3(N+1)(D(s)+1)$ with $D(s)$ as in \eqref{eq:Dsq}, then there are $x_1,x_2,x_3\in A^{k}$ with $k<n^{2D(s)}$ such that the triple $(x_ihx_i^{-1})$ is strongly full.
\end{proposition}

\subsection{A short transvection and the large-field case}
We now put everything together as in \Cref{sec:shorttransvection}.
By \Cref{prop:witnessq} there is a strongly full triple of short conjugates of $h$, and by \Cref{cor:sandwich} its block group contains a conjugate of $\SL_N(\F_{q'})$ or $\SU_N(q')$ as a subgroup of bounded index.
It remains to write a transvection of this subgroup as a short word in the triple.
By Schreier's lemma, a subgroup of index $\ell$ is generated by words of length less than $2\ell$ in the generators of the whole group, so the subgroup is generated by short words in the triple.
Inside it we then use the bounded-rank case of Babai's conjecture as in \Cref{sec:shorttransvection}, but now over all finite fields and also for special unitary groups.

\begin{theorem}[{\cite[Thm.~5.7]{BDHdim}}]\label{thm:boundedrankq}
Let $d\geq2$, let $L$ be $\SL_d(\F_{q})$ or $\SU_d(q)$, and let $S$ be a symmetric generating set of $L$.
Then
\[
  \diam(L,S)\leq2^{2^{O(d^2\log d)}}(\log q)^{O(d^2\log d)}.
\]
\end{theorem}

For $\SL_d(\F_q)$ this is the bound of Bajpai, Dona and Helfgott, which holds in every characteristic.\footnote{For prime fields, we used the stronger \Cref{thm:boundedrank}, which has a single exponential in $d$. But it requires the characteristic to exceed $2d$, the size of the matrices in their model of $\SL_d$ \cite[Main Theorem]{BDHuntwisted}, while here $q$ may be a large power of a small prime.}
They state it only for the untwisted classical groups, but they note that their argument applies to connected almost simple groups in general, and they realize $\SU_d(q)$ as the group of $\F_q$-points of such a group \cite[\S\S5--6]{BDHdim}.

\begin{proposition}\label{prop:transvectionq}
Let $s\geq2$ and $n\geq N$, let $A$ be a symmetric generating set of $G=\SL_n(\F_q)$, and let $h\in A$ have support $s$.
If $q>3(N+1)(D(s)+1)$ with $D(s)$ as in \eqref{eq:Dsq}, then $A^{m}$ contains a transvection for some
\[
  m\leq n^{2D(s)}\,2^{2^{O(s^2\log s)}}(\log q)^{O(s^2\log s)}.
\]
\end{proposition}

\begin{proof}
Let $D=D(s)$.
By \Cref{prop:witnessq}, there are $x_1,x_2,x_3\in A^{k}$ with $k<n^{2D}$ such that the triple $(h_1,h_2,h_3)$ with $h_i=x_ihx_i^{-1}$ is strongly full, and then $h_i^{\pm1}\in A^{2k+1}$.
By \cond{F1} and \Cref{lem:gramgroup}, the $h_i$ fix the co-block $W$ pointwise, and restriction to the block $U$ is an isomorphism of $\langle h_1,h_2,h_3\rangle$ onto the block group $H\leq\SL_N(\F_q)$.
By \Cref{lem:fullq} and \Cref{cor:sandwich}, which applies as $N=3s\geq6$, there are $g\in\SL_N(\Fb)$ and a power $q'$ of $p$ such that $gHg^{-1}$ contains $L=\SL_N(\F_{q'})$ or $L=\SU_N(q')$ as a subgroup of index at most $N^2$.
Equivalently, $H$ contains $g^{-1}Lg$, and we let $K\leq\langle h_1,h_2,h_3\rangle$ be the subgroup corresponding to $g^{-1}Lg$ under the restriction isomorphism, so that $K\cong L$.

By Schreier's lemma, $K$ is generated by a symmetric set $S$ of words of length at most $2N^2$ in the $h_i^{\pm1}$.
Since $q'^{N^2-1}/2\leq|L|\leq|H|\leq q^{N^2}$, we have $\log q'\leq2\log q$, so \Cref{thm:boundedrankq} gives
\[
  \diam(K,S)\leq2^{2^{O(s^2\log s)}}(\log q)^{O(s^2\log s)}.
\]
Let $t\in L$ be a transvection of $L$, for instance an elementary matrix in $\SL_N(\F_{q'})$ or a unitary transvection in $\SU_N(q')$.
Then $g^{-1}tg\in H$ has $\rank(g^{-1}tg-1)=1$, as conjugation does not change ranks, so the corresponding element of $K$ acts on $U$ as a transvection and trivially on $W$, and it is a transvection of $G$.
It is a word of length at most $\diam(K,S)$ in $S\subseteq A^{(2k+1)2N^2}$, so it lies in $A^{m}$ for some
\[
  m\leq n^{2D}\,2^{2^{O(s^2\log s)}}(\log q)^{O(s^2\log s)}.
\]
This completes the proof.
\end{proof}

We can now deduce the large-field case of our main theorem for all finite fields.

\begin{proof}[Proof of \Cref{thm:largep}]
As explained in \Cref{sec:guide}, we may assume that $s\geq2$ and that $A$ contains an element of support $s$.
Put $q_0(s)=3(N+1)(D(s)+1)$ with $D(s)$ as in \eqref{eq:Dsq}.
We will choose $C(s)\geq q_0(s)$, so that $q>C(s)$ gives $q>q_0(s)$.
If $n<N$, then \Cref{thm:boundedrankq} gives
\[
  \diam(G,A)\leq2^{2^{O(s^2\log s)}}(\log q)^{O(s^2\log s)}.
\]
Otherwise, by \Cref{prop:transvectionq} the set $X=A^{m}$ contains a transvection for some
\[
  m\leq n^{2D(s)}\,2^{2^{O(s^2\log s)}}(\log q)^{O(s^2\log s)}.
\]
It is symmetric and generates $G$, so \Cref{thm:halasi} and \eqref{eq:reduction} give $\diam(G,A)\leq m\cdot(n\log q)^{O(1)}$.
In both cases the diameter is at most $(n\log q)^{C(s)}$ with $C(s)=\exp(\exp(O(s^{10}\log s)))$, and as $q_0(s)$ is of the same size, we may indeed take $C(s)\geq q_0(s)$.
\end{proof}

Together with the small-field case for $q\leq C(s)$, this completes the proof of our main theorem.

\begin{remark}\label{rem:eigenspace}
In this paper the support of an element $g$ is $\rank(g-1)$, the codimension of its fixed space.
A related notion, used for example in \cite[Def.~4.1.1]{LarsenShalevTiep} and \cite[\S2.5]{EberhardJezernik}, is the smallest codimension of an eigenspace,
\[
  \min_{\lambda\in\overline{\F}_q}\rank(g-\lambda).
\]
It is at most our support, and unlike it, it does not change under multiplication by scalars.
\Cref{thm:main} also holds for this notion, with $s$ replaced by $2s$.
Namely, if $A$ contains a nonscalar element $g$ with an eigenspace of codimension at most $s$, then
\[
  \diam(G,A)\leq(n\log q)^{C(2s)+4},
\]
with either value of $C(s)$ from \Cref{thm:main}.

To see this, note first that if $(n,q)$ is $(2,2)$ or $(2,3)$, then $\diam(G,A)<|G|\leq24$ and the bound is trivial.
So we may assume that $G$ is quasisimple.
Let $\lambda\in\overline{\F}_q$ be such that $h=\lambda^{-1}g$ has support $t\leq s$.
For $x\in G$, the commutator $[g,xgx^{-1}]=[h,xhx^{-1}]$ lies in $G$ and has support at most $2t$ by \Cref{lem:commutator}.
This commutator is nontrivial for some $x\in G$, as otherwise the conjugates of $g$ commute pairwise and generate an abelian normal subgroup of $G$, which is central, hence scalar, as $G$ is quasisimple, while $g$ is not.
To find such an $x$ in $A$, let $G$ act on $\End(V)$ by conjugation.
A conjugate $Y$ of $g$ commutes with $g$ if and only if the matrix $gY-Yg$ vanishes, so some entry $F(Y)$ of $gY-Yg$, a linear functional on $\End(V)$, does not vanish at some conjugate of $g$.
By \Cref{lem:escape} there is $x\in A^{k}$ with $k<n^2$ and $F(xgx^{-1})\neq0$, and then $[g,xgx^{-1}]\neq1$ lies in $A^{4k+4}\subseteq A^{4n^2}$.
So \Cref{thm:main} applies to the symmetric generating set $A^{4n^2}$, and the first inequality of \eqref{eq:reduction} gives $\diam(G,A)\leq4n^2\cdot(n\log q)^{C(2s)}\leq(n\log q)^{C(2s)+4}$.
\end{remark}

\bibliographystyle{alpha}
\bibliography{biblio}

\end{document}